\documentclass[11pt]{amsart}

\usepackage[margin=1in]{geometry}
\usepackage{amsmath,amssymb,amsthm}
\usepackage{enumitem}
\usepackage{xstring}
\usepackage{tikz}

\newtheorem{theorem}{Theorem}[section]
\newtheorem{corollary}[theorem]{Corollary}
\newtheorem{proposition}[theorem]{Proposition}
\newtheorem{lemma}[theorem]{Lemma}

\theoremstyle{definition}
\newtheorem*{remark}{Remark}
\newtheorem{definition}[theorem]{Definition}
\newtheorem{example}[theorem]{Example}
\numberwithin{equation}{section}

\def\Sn{S_n}
\def\abs#1{\big\lvert#1\big\rvert}
\def\two{\twoheadrightarrow}

\DeclareMathOperator\ch{ch}
\DeclareMathOperator\coch{\overline{ch}}
\DeclareMathOperator\chv{\mathbf{ch}}
\DeclareMathOperator\cochv{\overline{\mathbf{ch}}}
\DeclareMathOperator\pos{pos}
\DeclareMathOperator\asc{asc}
\DeclareMathOperator\red{red}
\DeclareMathOperator\id{id}

\DeclareMathOperator\rk{rk}

\definecolor{edgeblue}{HTML}{9ABCD8}
\definecolor{cream}{HTML}{FBFBF2}
\definecolor{edgecoral}{HTML}{C29080}
\definecolor{labelcoral}{HTML}{7F3B28}

\newcommand{\perm}[1]{%
	\def\Perm{#1}
	\StrSubstitute{\Perm}{,}{\,}
}

\title[A DAG on permutations from the affine 0-Hecke algebra]{A DAG structure on permutations arising from the affine 0-Hecke algebra}

\author{Juan B. Gil, Luc Lapointe, Michael D. Weiner}
\thanks{This work was supported by the Fondo Nacional de Desarrollo Cient\'ifico y Tecnol\'ogico de Chile (FONDECYT) Regular Grant \#1250376.}

\begin{document}
\maketitle

\begin{abstract}
We study a directed graph on the symmetric group that arises in the construction of complete sets of orthogonal idempotents in the affine $0$-Hecke algebra. Its vertices are permutations, and there is an arrow $\sigma\to\tau$ whenever the sum of the cocharge vector of $\sigma$ and the charge vector of $\tau$ has pairwise distinct entries; here the charge and cocharge vectors are the positional refinements of the classical Lascoux--Sch\"utzenberger statistics. We prove that this graph is a directed acyclic graph (DAG), which is precisely what makes the idempotents finite sums, and we study its structure: the total charge is nondecreasing along arrows, the graph is invariant under rotation of the one-line notation, and arrows connect only permutations whose quotient is non-separable. We also study a natural refinement of the relation restricted to the residue classes of the total charge modulo $n$; these classes all have $(n-1)!$ elements, and the refinement gives $n$ pairwise isomorphic DAGs. We then introduce a ranked poset on each residue class, generated by the resolution of ``big'' descents (including a cyclic one), with rank function given by a cyclic cocharge, and a Bruhat-type refinement of it. The refined arrow relation is contained in this Bruhat-type order, and the rank decreases strictly along arrows.
\end{abstract}

%%%%%%%%%%%%%%%%%%%%%%%%%%%%%%%%%%%%%%%%%%%%%%%%%%%%
\section{Introduction}
\label{sec:intro}

This paper grew out of a question in the affine $0$-Hecke algebra. Let $\mathbb{C}[x^{\pm}]=\mathbb{C}[x_1^{\pm1},\dots,x_n^{\pm1}]$, and let $H^{(n)}$ be the algebra of operators on $\mathbb{C}[x^{\pm}]$ generated by the Demazure operators 
\[ \pi_i=\frac{x_i-x_{i+1}s_i}{x_i-x_{i+1}},\quad 1\le i\le n-1, \]
together with the multiplications by Laurent polynomials. In \cite{LL26}, the second author constructs complete sets of orthogonal idempotents in $H^{(n)}$, that is, families of $n!$ mutually orthogonal idempotents indexed by the elements of the symmetric group $\Sn$ and summing to the identity. The building blocks are the elements
\begin{equation}\label{eq:psi}
 \psi_\sigma \;=\; (-1)^{\ell(\sigma w_0)}\; x^{\chv(\sigma)}\;\partial_{w_0}\;x^{\cochv(\sigma)}, \quad \sigma\in\Sn,
\end{equation}
where $w_0$ is the decreasing permutation, $\ell(w)$ is the length of $w$, $\partial_{w_0}=\frac{1}{a_\delta}\sum_{w\in\Sn}(-1)^{\ell(w)}w$ is the maximal divided difference, $a_\mu=\sum_{w}(-1)^{\ell(w)}w(x^{\mu})$ is the alternant, $\delta=(n-1,\dots,1,0)$, and $\chv(\sigma)$, $\cochv(\sigma)\in\mathbb{N}_0^n$ are the \emph{charge} and \emph{cocharge vectors} of $\sigma$ (see Section~\ref{sec:charge-cocharge}). These are obtained by scanning the values $1,2,\dots,n$ of $\sigma$ in increasing order and recording, at the position of each value, how many times so far the next value has appeared to the right (charge) or to the left (cocharge) of the previous one. The sums of their coordinates are the classical charge and cocharge of Lascoux and Sch\"utzenberger \cite{LS78} (see Proposition~\ref{prop:LS-charge}), but in \eqref{eq:psi} the full vectors are needed.

Since $\partial_{w_0}\,x^{\mu}\,\partial_{w_0}=\frac{a_\mu}{a_\delta}\,\partial_{w_0}$, every product $\psi_\sigma\,\psi_\tau$ reduces to
\begin{equation*}%\label{eq:product}
 \psi_\sigma\,\psi_\tau \;=\; \pm\,\frac{a_{\cochv(\sigma)+\chv(\tau)}}{a_\delta}\;\psi_\sigma\;x^{\cochv(\tau)-\cochv(\sigma)},
\end{equation*}
and $a_\mu=0$ exactly when $\mu$ has a repeated entry. We write $\sigma\to\tau$ if the entries of $\cochv(\sigma)+\chv(\tau)$ are pairwise distinct, and call the resulting directed graph on $\Sn$ the \emph{charge-cocharge graph}. The building blocks $\psi_\sigma$ are then used to define an orthogonal family of idempotents
\begin{equation}\label{eq:L}
L_\sigma \;=\; \psi_\sigma \;+\; \sum (-1)^{\ell}\; \psi_\sigma\,\psi_{\tau^{(1)}}\cdots\psi_{\tau^{(\ell)}},
\end{equation}
where the sum runs over all directed paths $\sigma\to \tau^{(1)}\to\cdots\to \tau^{(\ell)}$, $\ell\ge 1$, with distinct consecutive vertices, which is a finite sum precisely when the graph has no directed cycles other than loops. 

The charge monomials $x^{\chv(\sigma)}$ are not new objects. Up to a reindexing of $\Sn$, they are the \emph{descent monomials} of Garsia and Stanton~\cite{GS84}: if $\pi=(\sigma^{-1})^r$, then
\[ x^{\chv(\sigma)}=\prod_{i\in\mathrm{Des}(\pi)}x_{\pi(1)}\cdots x_{\pi(i)}, \]
as can be seen in Proposition~\ref{prop:GS}. This identity, due to Hanada~\cite{Han25}, refines $\ch(\sigma)=\mathrm{maj}(\pi)$ to the level of vectors. Since the descent monomials form a basis of $\mathbb{C}[x_1,\dots,x_n]$ as a module over the symmetric polynomials \cite{Gar80,GS84}, this gives a direct explanation of the fact, obtained in \cite{LL26} from the acyclicity of the charge-cocharge graph, that the charge monomials form a basis of $\mathbb{C}[x^{\pm}]$ over the ring $\Lambda$ of symmetric Laurent polynomials. 

A second complete set of orthogonal idempotents $\{G_\sigma\}_{\sigma\in\Sn}$ is constructed in \cite{LL26}, this time out of the non-symmetric Macdonald polynomials $f_\sigma=E_{\chv(\sigma)}(x;q,t)$ at $q=1$, $t=0$. Let $\pi_{w_0}=\partial_{w_0}x^{\delta}$ be the longest Demazure operator. Together with a dual family $\hat g_\sigma$, obtained, up to normalization, from $f_{w_0\sigma}$ by the substitution $x_j\mapsto x_j^{-1}$ and multiplication by $x^{-\delta}$, the polynomials $f_\sigma$ form biorthogonal $\Lambda$-bases of $\mathbb{C}[x^{\pm}]$ for the pairing $\langle h,k\rangle=\pi_{w_0}(hk)$. As a consequence, the operators
\[ G_{u,v} \;=\; (-1)^{\ell(w_0v)}\,f_u\,\pi_{w_0}\,\hat g_v, \quad u,v\in\Sn, \]
multiply like matrix units, $G_{u,v}G_{w,\sigma}=\delta_{v,w}\,G_{u,\sigma}$, and their diagonal elements $G_\sigma=G_{\sigma,\sigma}$ form another orthogonal family of idempotents. In contrast with \eqref{eq:L}, no correction by chain sums is needed here, since the orthogonality comes directly from the biorthogonality of the two families. The combinatorics behind $\{G_\sigma\}$ is instead that of the action of the operators $1-\pi_i$ on the $f_\sigma$'s, which is encoded by the ranked poset of Section~\ref{sec:rankedPoset}. In this sense, Proposition~\ref{prop:strong-vs-bruhat}, which shows that the refined arrows $\sigma\two\tau$ of the charge-cocharge graph are contained in a Bruhat-type refinement of this poset, relates the combinatorics underlying the two families $\{L_\sigma\}$ and $\{G_\sigma\}$.

Table~\ref{tab:dictionary} summarizes the correspondence between the combinatorics of this paper and the algebra of \cite{LL26}. The last four rows refer to the Macdonald polynomials $f_\sigma$.

\begin{table}[ht]
\renewcommand{\arraystretch}{1.25}
\begin{tabular}{@{}l@{\quad\;$\longleftrightarrow$\;\quad}l@{}}
\hline
\multicolumn{1}{@{}l}{\rule{0pt}{12pt}\qquad\textit{Combinatorics of $\Sn$}} & \multicolumn{1}{l@{}}{\qquad\textit{Algebra in $H^{(n)}$}}\\[1pt]
\hline
\rule{0pt}{14pt}%
$\chv(\sigma)+\cochv(\sigma)+\mathbf{1}=\sigma$ & $\psi_\sigma^2=\psi_\sigma$ \\
$\sigma\to\tau$ & $\psi_\sigma\psi_\tau\ne0$ \\
$(\Sn,\to)$ is acyclic & $L_\sigma$ in \eqref{eq:L} is a finite sum \\
$x^{\chv(\sigma)}$ is a descent monomial & $\{x^{\chv(\sigma)}\}$ is a $\Lambda$-basis of $\mathbb{C}[x^{\pm}]$ \\
$\sigma\two\tau$ & $\psi_\sigma\psi_\tau=\pm\,e_n^{\,m}\,\psi_\sigma\,x^{\cochv(\tau)-\cochv(\sigma)}$ \\[2pt]
\hline
\rule{0pt}{14pt}%
$\sigma\mapsto\sigma\circ\varrho$, \ $\varrho=2\,3\cdots n\,1$ & $f_{\sigma\circ\varrho}=\omega f_\sigma$, \ $\omega f=x_n f(x_n,x_1,\dots,x_{n-1})$ \\
$\ch(\sigma)\equiv\kappa \!\pmod n$: the classes $\Sn^{(\kappa)}$ & components of the poset carrying $\{f_\sigma\}$ \\
$\sigma\gtrdot\sigma\circ s_i$ \ ($i$ a big descent) & $(1-\pi_i)f_\sigma=-f_{\sigma\circ s_i}$ \\
$\sigma\in G_n$ \ (cyclic Catalan condition) & $f_\sigma=x^{\chv(\sigma)}$ is a monomial \\[2pt]
\hline
\end{tabular}
\bigskip
\caption{Dictionary between this paper and \cite{LL26}. The identities in the last four rows are read modulo $x_1\cdots x_n=1$; the big descent $i$ ranges over $\mathbb{Z}/n$, with $i=0$ the big cyclic descent and $\pi_0$ an affine Demazure operator. In the fifth row, $e_n=x_1\cdots x_n$, $m=(\ch(\tau)-\ch(\sigma))/n$, and $\two$ is the refinement of $\to$ studied in Section~\ref{sec:stronger_relation}.}
\label{tab:dictionary}
\end{table}

In Section~\ref{sec:charge-cocharge}, we collect the basic properties of the charge and cocharge vectors. We characterize the vectors that arise as charge vectors (Proposition~\ref{prop:valid-charge}), which include all Catalan words (Corollary~\ref{cor:catalan-words}), and show that the largest entry of $\chv(\sigma)$ is the number of ascents of $\sigma^{-1}$ (Proposition~\ref{prop:max-charge}). We also describe how the charge vector behaves under direct and skew sums of permutations. As a consequence, the layered permutations are precisely those with a nondecreasing charge vector (Proposition~\ref{prop:layered}), and $\max(\chv(\sigma))=\asc(\sigma)$ whenever $\sigma$ is separable (Proposition~\ref{prop:separable}).

Our main result of this paper is the following acyclicity statement (Theorem~\ref{thm:acyclicity}):
\begin{center}
if $\sigma_1\to\sigma_2\to\cdots\to\sigma_\ell\to\sigma_1$ in $\Sn$, then $\sigma_1=\sigma_2=\cdots=\sigma_\ell$.
\end{center}
The proof relies on two basic features of the relation $\to$ established in Section~\ref{sec:relation}: the total charge $\ch(\sigma)=\sum_j\chv(\sigma)_j$ is nondecreasing along arrows (Lemma~\ref{lem:shift}), and the relation is invariant under the rotation $\sigma\mapsto\sigma\circ\varrho$ of the one-line notation (Proposition~\ref{prop:cyclage}). We also show that arrows only connect permutations that are ``far enough apart'' in the following sense. Write $\sigma=\pi\circ\tau$, so that $\pi=\sigma\circ\tau^{-1}$ is the relabeling of values that turns $\tau$ into $\sigma$, and $\sigma=\tau$ exactly when $\pi=\id_n$. We show (Proposition~\ref{prop:non-separable}) that if $\sigma\to\tau$ and $\sigma\ne\tau$, then $\pi$ is not separable, that is, $\pi$ must contain one of the patterns $2413$ or $3142$. Thus $\sigma$ can never be obtained from $\tau$ by relabeling fewer than four values. In particular, the charge-cocharge graph has no nontrivial edges for $n\le3$,
and for $n=4$ each of its eight edges $\sigma\to\tau$, $\sigma\ne\tau$, listed in \eqref{eqn:n4arrows}, satisfies $\sigma\circ\tau^{-1}\in\{2413,3142\}$. 

Since the rotation $\sigma\mapsto\sigma\circ\varrho$ shifts the total charge $\ch$ by one modulo $n$, the corresponding residue classes $\Sn^{(\kappa)}=\{\sigma:\ch(\sigma)\equiv\kappa \!\pmod n\}$ are permuted cyclically, and we prove in Section~\ref{sec:dag} that these classes all have $(n-1)!$ elements (Proposition~\ref{prop:equal-classes}). The refinement $\sigma\two\tau$ of Section~\ref{sec:stronger_relation}, in which $\cochv(\sigma)+\chv(\tau)$ is required to be a permutation of $n$ consecutive integers, only connects permutations in the same residue class, and we obtain $n$ pairwise isomorphic DAGs $(\Sn^{(\kappa)},\two)$ (Theorem~\ref{thm:dag}).

In Section~\ref{sec:rankedPoset}, we equip each residue class with a ranked partial order $\preceq$, generated by swapping the entries of a \emph{big descent} $\sigma(i)>\sigma(i+1)+1$ or of a \emph{big cyclic descent} $\sigma(n)>\sigma(1)+1$. Each class has a unique maximum (a rotation of the identity) and a unique minimum (a rotation of the decreasing permutation), of rank $\binom n3$, and the rank is a cyclic cocharge given by
\[ \rk(\sigma)=\sum_{k=1}^{n-2}\,\coch(\sigma^{(k)}), \] 
where $\sigma^{(k)}$ is obtained from $\sigma$ by peeling off $1,\dots,k$ cyclically (Proposition~\ref{prop:rank}). Each component coincides, up to reversing the order, with the poset of circular permutations of Abram, Chapelier-Laget and Reutenauer \cite{ACR21}, which corresponds to an interval of the affine symmetric group for the left weak order. What is relevant here is that, by the results of \cite{LL26}, its covering relations are realized by the operators $1-\pi_i$ acting on the Macdonald family $\{f_\sigma\}$, and that $f_\sigma$ is a monomial exactly for the $C_{n-1}$ permutations in each class satisfying the cyclic Catalan condition of Proposition~\ref{prop:cyclic-catalan}. Finally, allowing Bruhat-type swaps of non-adjacent entries gives a refinement $\preceq_S$ with the same rank function (Section~\ref{subsec:bruhat}). This refinement seems better suited for organizing the arrow relations, and if $\sigma\two\tau$, then $\sigma\preceq_S\tau$. In particular, this implies that if $\sigma\two\tau$ and $\sigma\ne\tau$, then $\rk(\sigma)>\rk(\tau)$. The proof of this last result (Proposition~\ref{prop:strong-vs-bruhat}), which was obtained with the help of AI, is given in Appendix~\ref{app:proof}.

%%%%%%%%%%%%%%%%%%%%%%%%%%%%%%%%%%%%%%%%%%%%%%%%%%%%
\section{Charge and cocharge vectors}
\label{sec:charge-cocharge}

Let $\sigma$ be a permutation in $\Sn$, i.e., a bijection from $\{1,\dots, n\}$ to itself written in one-line notation. For $k \in \{1, \dots, n\}$, we write $\pos_{\sigma}(k)$ for the position of $k$ in $\sigma$, so $\sigma(\pos_{\sigma}(k)) = k$.

\begin{definition}[Charge and cocharge vectors]
Let $\sigma\in \Sn$ and let $i_k = \pos_{\sigma}(k)$. The \emph{charge vector} $\chv(\sigma)$ and \emph{cocharge vector} $\cochv(\sigma)$ are vectors of length~$n$ defined as follows. Set 
\[ \chv(\sigma)_{i_1} = 0 = \cochv(\sigma)_{i_1}. \] 
For $k = 2, 3, \dots, n$:
\begin{itemize}
\item If $i_k > i_{k-1}$ (value $k$ is to the right of value $k-1$):
\[  \chv(\sigma)_{i_k} = \chv(\sigma)_{i_{k-1}} + 1 \quad\text{and}\quad
    \cochv(\sigma)_{i_k} = \cochv(\sigma)_{i_{k-1}}. \]
\item If $i_k < i_{k-1}$ (value $k$ is to the left of value $k-1$):
\[ \chv(\sigma)_{i_k} = \chv(\sigma)_{i_{k-1}} \quad\text{and}\quad
    \cochv(\sigma)_{i_k} = \cochv(\sigma)_{i_{k-1}} + 1. \]
\end{itemize}
\end{definition}
In other words, we process the values $1, 2, \dots, n$ of $\sigma$ in order. At each step, if the current value appears to the right of the previous one, the charge increments by 1; if it appears to the left, the cocharge increments by 1. For example, if $\sigma=\perm{3,7,1,5,8,2,6,4}$, then we have
\smallskip
\begin{center}
\begin{tikzpicture}
\node at (-0.1,0) {$\sigma$};
\foreach \p/\i in {3/1,7/2,1/3,5/4,8/5,2/6,6/7,4/8}{
\node at (\i/2,0) {\p};
}
\node[below=5pt] at (-0.2,0) {\small $\chv\sigma$};
\foreach \c/\i in {1/1,3/2,0/3,2/4,4/5,1/6,3/7,2/8}{
\node[below=7pt] at (\i/2,0) {\scriptsize \c};
}
\node[below=16pt] at (-0.2,0) {\small $\cochv\sigma$};
\foreach \c/\i in {1/1,3/2,0/3,2/4,3/5,0/6,2/7,1/8}{
\node[below=20pt] at (\i/2,0) {\scriptsize \c};
}
\end{tikzpicture}
\end{center}
Thus $\chv(\sigma)=(1,3,0,2,4,1,3,2)$ and $\cochv(\sigma) =(1,3,0,2,3,0,2,1)$. In particular, if $\id_n$ denotes the identity in $\Sn$, then 
\[ \chv(\id_n) = (0,1,2,\dots,n-1) \;\text{ and }\; \cochv(\id_n) = (0,0,0,\dots,0). \]
By construction, the entries of the charge vector $\chv(\sigma) = (c_1,\dots,c_n)$ form a contiguous interval $[0,M]$ for some $0\le M<n$, and for every $1\le k\le M$, we have
\[ \min\{i: c_i =k-1\}  < \max\{i : c_i = k\}. \]
In other words, for every $1\le k\le M$, the leftmost occurrence of $k-1$ in $\chv(\sigma)$ appears to the left of the rightmost occurrence of $k$ in $\chv(\sigma)$. These properties characterize charge vectors.

\begin{proposition}\label{prop:valid-charge}
The map $\sigma\mapsto\chv(\sigma)$ is a bijection between $\Sn$ and the set of vectors \\
$v = (v_1, v_2, \ldots, v_n) \in \mathbb{N}_{0}^n$ satisfying:
\begin{enumerate}[label=\textup{(\roman*)}]
\item The values of $v$ form a contiguous interval $\{0, 1, \ldots, M\}$ for some $0\le M <n$.
\item For every $1 \leq k \leq M$, $\min\{i : v_i = k-1\} < \max\{i : v_i = k\}$.
\end{enumerate}
\end{proposition}
\begin{proof}
The fact that $\chv(\sigma)$ satisfies (i) and (ii) follows from the definition of charge. Now, if $v$ is a vector with the above properties, we let $\sigma\in\Sn$ be the unique permutation whose values appear in decreasing order within each level set of the vector $v$, and whose level sets are visited in increasing order of value. More precisely, if $v$ has its zeros at positions $i_1<i_2<\cdots<i_a$ (level set of $0$), we let 
\[ \sigma(i_1)=a, \; \sigma(i_2)=a-1, \dots, \sigma(i_a)=1. \]
If $v$ is $1$ at positions $i_{a+1}<\dots<i_{a+b}$ (level set of $1$), we let $\sigma(i_{a+1})=a+b$, \dots, $\sigma(i_{a+b})=a+1$. We continue until all $M+1$ level sets of $v$ have been covered. The permutation $\sigma$ obtained through this process clearly satisfies $\chv(\sigma)=v$. 

Conversely, if $\chv(\sigma) = v$, then the values of $\sigma$ with charge label $k$ form a run of consecutive values, each lying to the left of the previous one. Thus, for any $i < j$ with $v_i = v_j = k$, we have $\sigma(i) > \sigma(j)$. Hence $\sigma$  coincides with the permutation constructed above, and $\sigma\mapsto\chv(\sigma)$ is bijective.
\end{proof}

A \emph{Catalan word} of length $n$ is a sequence $(w_1,\dots,w_n)$ of nonnegative integers such that $w_1=0$ and $w_{i+1}\le w_i+1$ for $1\le i\le n-1$. It is well known that there are $C_n=\frac{1}{n+1}\binom{2n}{n}$ Catalan words of length $n$, see e.g.\ Baril, Kirgizov, and Vajnovszki \cite{BKV18}.

\begin{corollary}\label{cor:catalan-words}
Every Catalan word of length $n$ is the charge vector of a unique permutation in $\Sn$. In particular, there are $C_n$ permutations $\sigma\in\Sn$ such that $\chv(\sigma)$ is a Catalan word.
\end{corollary}
\begin{proof}
If $w$ is a Catalan word, its entries form an interval $\{0,1,\dots,M\}$ since $w_1=0$ and $w$ never increases by more than $1$. Moreover, for $1\le k\le M$, the first occurrence of $k$ in $w$ is immediately preceded by an entry equal to $k-1$, so $\min\{i: w_i=k-1\}<\max\{i : w_i = k\}$. The claim then follows from Proposition~\ref{prop:valid-charge}.
\end{proof}

The following properties are easy to verify. If $\sigma^r$ denotes the reverse of $\sigma$, then
\begin{equation}\label{eq:reverse}
 \chv(\sigma) = \cochv(\sigma^r)^r \;\text{ and }\; \cochv(\sigma) = \chv(\sigma^r)^r.
\end{equation}
Moreover, if $\sigma^c$ is the complement of $\sigma$, then
\begin{equation}\label{eq:complement}
 \cochv(\sigma) + \chv(\sigma^c) = M\cdot\mathbf{1},
\end{equation}
where $\mathbf{1}=(1,1,\dots,1)\in\mathbb{N}^n$ and $M=\max(\cochv(\sigma))=\max(\chv(\sigma^c))$.

\begin{definition}
The \emph{total charge} and \emph{total cocharge} of $\sigma$ are
\[ \ch(\sigma) = \sum_{j=1}^{n} \chv(\sigma)_j \;\text{ and }\; \coch(\sigma) = \sum_{j=1}^{n} \cochv(\sigma)_j. \]
\end{definition}

\begin{lemma}\label{lem:sum-ch-coch}
For every $\sigma \in \Sn$, we have
\[ \chv(\sigma) + \cochv(\sigma) = (\sigma(1)-1,\,\sigma(2)-1,\,\dots,\,\sigma(n)-1). \]
In particular, the entries of $\chv(\sigma) + \cochv(\sigma)$ are a permutation of $\{0, 1, \dots, n-1\}$, and
\[ \ch(\sigma) + \coch(\sigma) = \tbinom{n}{2}. \]
\end{lemma}

\begin{proof}
Let $w = \cochv(\sigma) + \chv(\sigma)$. If $\sigma(i_1)=1$, then $\chv(\sigma)_{i_1} = 0 = \cochv(\sigma)_{i_1}$ and so $w_{i_1}=0$. For each subsequent value of $\sigma$ (from 2 to $n$), exactly one of $\chv$ or $\cochv$ increments by 1 at the position of the given value. Therefore, if $k=\sigma(i_k)$, then $w_{i_k}=\cochv(\sigma)_{i_k} + \chv(\sigma)_{i_k} = k - 1$. In other words, for every $i\in\{1,\dots,n\}$, we have $w_i = \sigma(i)-1$. 
\end{proof}

\begin{lemma}\label{lem:total_charge}
For $\sigma\in\Sn$, we have
\[ \ch(\sigma) = \sum_{j=2}^{n}(n-j+1)\,\epsilon_j, \text{ where } \epsilon_j = \begin{cases} 1 & \text{if } \pos_{\sigma}(j) > \pos_{\sigma}(j-1), \\ 0 & \text{otherwise.} \end{cases} \]
In particular, $\epsilon_j$ only depends on the relative order of $j-1$ and $j$ in $\sigma$.
\end{lemma}
\begin{proof}
Let $\epsilon_1=0$. By definition of the charge vector, $\chv(\sigma)_{\pos_{\sigma}(j)} = \epsilon_1 + \cdots + \epsilon_{j}$, so
\[ \ch(\sigma) = \sum_{k=1}^{n}\sum_{j=1}^{k}\epsilon_j = \sum_{j=1}^{n}(n+1-j)\,\epsilon_j. \qedhere \]
\end{proof}

\begin{proposition}\label{prop:LS-charge}
For every $\sigma \in \Sn$, we have
\[ \ch(\sigma) = \mathrm{maj}\big((\sigma^{-1})^r\big), \]
where $\textup{maj}(\pi)=\!\!\sum\limits_{\pi(i)>\pi(i+1)}\!\! i$ \ denotes the major index of $\pi$.
\end{proposition}
\begin{proof}
This is a consequence of Lemma~\ref{lem:total_charge}. If $\pi = (\sigma^{-1})^r$, then $\pi(i) = \pos_\sigma(n+1-i)$. Therefore, $\pi(n-j) = \pos_\sigma(j+1)$ and $\pi(n-j+1)=\pos_\sigma(j)$, so $\pi$ has a descent at position $n-j$ if and only if $\epsilon_{j+1}=1$, and we get
\[ \mathrm{maj}(\pi) = \sum_{j=1}^{n-1}(n-j)\,\epsilon_{j+1} = \sum_{j=2}^{n}(n-j+1)\,\epsilon_{j} = \ch(\sigma). \qedhere \]
\end{proof}

\begin{remark}
It follows that $\ch(\sigma)$ agrees with the classical Lascoux--Sch\"utzenberger \cite{LS78} charge of $\sigma$; in the convention of Macdonald \cite[Ch.~III, \S6]{Mac95}, it is the charge of the reversed word $\sigma^r$.
\end{remark}

The proof of Proposition~\ref{prop:LS-charge} in fact identifies the charge vector itself, and not only its sum, with a classical object. For $\pi\in\Sn$ with descent set $\mathrm{Des}(\pi)=\{i:\pi(i)>\pi(i+1)\}$, the \emph{descent monomial} of Garsia and Stanton \cite{GS84} is
\[ \mathrm{gs}_\pi \;=\; \prod_{i\in\mathrm{Des}(\pi)} x_{\pi(1)}x_{\pi(2)}\cdots x_{\pi(i)}, \]
so the exponent of $x_{\pi(j)}$ in $\mathrm{gs}_\pi$ is the number of descents of $\pi$ at positions $\ge j$, and $\deg \mathrm{gs}_\pi=\mathrm{maj}(\pi)$.

\begin{proposition}[see also {\cite[Lemma~3.1]{Han25}}] \label{prop:GS}
For every $\sigma\in\Sn$, we have $x^{\chv(\sigma)}=\mathrm{gs}_{\pi}$ with $\pi=(\sigma^{-1})^r$. Consequently, $x^{\cochv(\sigma)}=w_0\big(\mathrm{gs}_{\pi'}\big)$ with $\pi'=((\sigma^r)^{-1})^r$, where $w_0$ acts on $\mathbb{C}[x]$ by $x_i\mapsto x_{n+1-i}$.
\end{proposition}
\begin{proof}
As in the proof of Proposition~\ref{prop:LS-charge}, $\pi(j)=\pos_\sigma(n+1-j)$, and $\pi$ has a descent at position $n-j$ if and only if $\epsilon_{j+1}=1$. Hence the exponent of $x_{\pos_\sigma(k)}=x_{\pi(n+1-k)}$ in $\mathrm{gs}_\pi$ is the number of descents of $\pi$ at positions $\ge n+1-k$, that is, $\#\{j\le k:\epsilon_j=1\}=\epsilon_1+\cdots+\epsilon_k$, which by the proof of Lemma~\ref{lem:total_charge} is $\chv(\sigma)_{\pos_\sigma(k)}$. The second statement follows from $\cochv(\sigma)=\chv(\sigma^r)^r$ in \eqref{eq:reverse}.
\end{proof}

\begin{remark}
Garsia and Stanton proved that $\{\mathrm{gs}_\pi\}_{\pi\in\Sn}$ is a basis of $\mathbb{C}[x_1,\dots,x_n]$ as a module over the ring of symmetric polynomials \cite{Gar80,GS84}. Since $x^{\cochv(\sigma)}$ is obtained from a descent monomial by permuting the variables, and since inverting $e_n=x_1\cdots x_n$ turns $\mathbb{C}[x]$ into $\mathbb{C}[x^{\pm}]$ and symmetric polynomials into symmetric Laurent polynomials $\Lambda$, both $\{x^{\chv(\sigma)}\}$ and $\{x^{\cochv(\sigma)}\}$ are $\Lambda$-bases of $\mathbb{C}[x^{\pm}]$. In this context, Proposition~\ref{prop:valid-charge} is the description of the exponent vectors of descent monomials, and Corollary~\ref{cor:catalan-words} says which descent monomials have a Catalan word as exponent vector.
\end{remark}

\begin{proposition}\label{prop:max-charge}
For every $\sigma\in\Sn$, we have $\max(\chv(\sigma)) = \asc(\sigma^{-1})$.
\end{proposition}
\begin{proof}
By the proof of Lemma~\ref{lem:total_charge}, the charge label of value $k$ in $\sigma$ is given by $\epsilon_1+\cdots+\epsilon_k$. These labels are nondecreasing in $k$, so the maximum entry of $\chv(\sigma)$ is the label of $n$, namely $\epsilon_1+\cdots+\epsilon_{n}$. Since $\pos_\sigma(k)=\sigma^{-1}(k)$, we have $\epsilon_k=1$ if and only if $\sigma^{-1}(k-1) < \sigma^{-1}(k)$, which gives an ascent of $\sigma^{-1}$. Hence $\max(\chv(\sigma))=\asc(\sigma^{-1})$.
\end{proof}

We finish this section by examining how the charge vector behaves under the direct sum $\pi\oplus\tau$ and the skew sum $\pi\ominus\tau$ of permutations, which leads to a description of the charge vectors of some pattern-avoiding classes. Separable permutations will be discussed again in Proposition~\ref{prop:non-separable}.

If $|\pi|=\ell_\pi$ and $|\tau|=\ell_\tau$, then $\pi\oplus\tau$ is the permutation of size $\ell_\pi+\ell_\tau$ defined as
\[  (\pi\oplus\tau)(i) = 
	\begin{cases} 
	\pi(i) &\text{if } 1\le i\le \ell_\pi,\\
	\tau(i-\ell_\pi) + \ell_\pi &\text{if } \ell_\pi+1\le i\le \ell_\pi+\ell_\tau.
	\end{cases}
\]
Therefore, $\chv(\pi\oplus\tau)$ is the vector such that 
\begin{equation}\label{eq:directSum}
  \chv(\pi\oplus\tau)_i = 
	\begin{cases} 
	\chv(\pi)_i &\text{if } 1\le i\le \ell_\pi,\\
	\chv(\tau)_{i-\ell_\pi} +  \max(\chv(\pi))+1 &\text{if } \ell_\pi+1\le i\le \ell_\pi+\ell_\tau.
	\end{cases}
\end{equation}
In particular, we have 
\[ \max(\chv(\pi\oplus\tau)) =  \max(\chv(\pi)) + \max(\chv(\tau))+1. \]

For the skew sum $\pi\ominus\tau$, we have
\[  (\pi\ominus\tau)(i) = 
	\begin{cases} 
	\pi(i) + \ell_\tau &\text{if } 1\le i\le \ell_\pi,\\
	\tau(i-\ell_\pi) &\text{if } \ell_\pi+1\le i\le \ell_\pi+\ell_\tau,
	\end{cases}
\]
and therefore,  
\begin{equation}\label{eq:skewSum}
  \chv(\pi\ominus\tau)_i = 
	\begin{cases} 
	\chv(\pi)_i + \max(\chv(\tau)) &\text{if } 1\le i\le \ell_\pi,\\
	\chv(\tau)_{i-\ell_\pi} &\text{if } \ell_\pi+1\le i\le \ell_\pi+\ell_\tau.
	\end{cases}
\end{equation}
In particular, 
\[ \max(\chv(\pi\ominus\tau)) =  \max(\chv(\pi)) + \max(\chv(\tau)). \]

\medskip
For $k\in\mathbb{N}$ let $\delta_k$ denote the decreasing permutation $\delta_k = k\,(k-1)\cdots 1$.

\begin{proposition}\label{prop:layered}
A permutation $\sigma \in \Sn$ has a nondecreasing charge vector if and only if $\sigma$ is layered, i.e.\ it avoids the patterns $231$ and $312$.
\end{proposition}
\begin{proof}
A layered permutation is a direct sum $\sigma = \delta_{\ell_1}\oplus\delta_{\ell_2}\oplus\cdots\oplus\delta_{\ell_m}$ of decreasing permutations. We proceed by induction on the number of layers.

If $\sigma$ has a single layer, then $\sigma$ is decreasing and $\chv(\sigma) = (0,0,\dots,0)$. If $\sigma = \pi\oplus\tau$ with $\pi$ a single decreasing layer and $\tau$ layered with fewer layers, then by induction $\chv(\tau)$ is nondecreasing. By \eqref{eq:directSum}, the first $\ell_\pi$ entries of $\chv(\sigma)$ coincide with $\chv(\pi) = (0,\dots,0)$, while the remaining $\ell_\tau$ entries are the entries of $\chv(\tau)$ shifted up by $\max(\chv(\pi))+1 = 1$. Since $\chv(\tau)$ is nondecreasing with minimum value $0$, the shifted vector is nondecreasing with minimum value $1$, and so $\chv(\sigma)$ is nondecreasing.

Conversely, suppose $\chv(\sigma) = (c_1,c_2,\dots,c_n)$ is nondecreasing. By Proposition~\ref{prop:valid-charge}, the entries form a contiguous interval $\{0,1,\dots,M\}$ for some $0\le M<n$, so $\chv(\sigma)$ must be of the form
\[ \chv(\sigma) = (0,\dots,0,1,\dots,1,\dots,M,\dots,M). \]
Let $\ell_j$ be the number of entries equal to $j$ in $\chv(\sigma)$, and let $\delta_{\ell_j}$ be the decreasing permutation of size $\ell_j$. By \eqref{eq:directSum}, we have $\chv(\delta_{\ell_0}\oplus\cdots\oplus\delta_{\ell_M}) = \chv(\sigma)$, and therefore $\sigma = \delta_{\ell_0}\oplus\cdots\oplus\delta_{\ell_M}$.
% by Proposition~\ref{prop:valid-charge}.
\end{proof}

Recall that a permutation is called \emph{separable} if it can be built from the permutation $1$ by repeatedly applying the operations $\oplus$ and $\ominus$. Equivalently, separable permutations are those that avoid the patterns $2413$ and $3142$ (see e.g.~Kitaev \cite{Kitaev11}). In particular, every separable permutation of size $n\ge 2$ can be written as a direct sum or a skew sum of two separable permutations.

\begin{proposition}\label{prop:separable}
If $\sigma$ is separable, then $\asc(\sigma)=\asc(\sigma^{-1})$. Consequently,
\[ \max(\chv(\sigma)) = \asc(\sigma). \]
\end{proposition}
\begin{proof}
We proceed by induction on $n$; the case $n=1$ is trivial. It is straightforward to check that
\[ (\pi\oplus\tau)^{-1} = \pi^{-1}\oplus\tau^{-1} \;\text{ and }\; (\pi\ominus\tau)^{-1} = \tau^{-1}\ominus\pi^{-1}. \]
Moreover, the junction of a direct sum creates an ascent, while the junction of a skew sum creates a descent, so
\[ \asc(\pi\oplus\tau) = \asc(\pi)+\asc(\tau)+1 \;\text{ and }\; \asc(\pi\ominus\tau) = \asc(\pi)+\asc(\tau). \]
Now, if $\sigma=\pi\oplus\tau$ with $\pi$ and $\tau$ separable, then by the inductive hypothesis,
\[ \asc(\sigma^{-1}) = \asc(\pi^{-1}\oplus\tau^{-1}) = \asc(\pi^{-1})+\asc(\tau^{-1})+1 = \asc(\pi)+\asc(\tau)+1 = \asc(\sigma). \]
Similarly, if $\sigma=\pi\ominus\tau$, then
\[ \asc(\sigma^{-1}) = \asc(\tau^{-1}\ominus\pi^{-1}) = \asc(\tau^{-1})+\asc(\pi^{-1}) = \asc(\tau)+\asc(\pi) = \asc(\sigma). \]
The last statement follows from Proposition~\ref{prop:max-charge}.
\end{proof}

\begin{remark}
The identity $\asc(\sigma)=\asc(\sigma^{-1})$, equivalently $\mathrm{des}(\sigma)=\mathrm{des}(\sigma^{-1})$, for separable permutations was observed by Fu, Lin, and Zeng \cite[Equation~(5.2)]{FLZ18}. The identity may fail for non-separable permutations. For example, $\chv(2413)=(0,1,0,1)$ has maximum $1$, but $\asc(2413)=2$. Similarly, $\chv(3142)=(1,0,2,1)$ has maximum $2$, but $\asc(3142)=1$.
\end{remark}

Since each of the patterns $2413$ and $3142$ contains all four patterns $132$, $213$, $231$, and $312$, every permutation avoiding at least one of these four patterns is separable. Thus we obtain the following.

\begin{corollary}\label{cor:3-patterns}
If $\sigma$ avoids any of the patterns $132$, $213$, $231$, $312$, then $\max(\chv(\sigma)) = \asc(\sigma)$.
\end{corollary}

%%%%%%%%%%%%%%%%%%%%%%%%%%%%%%%%%%%%%%%%%%%%%%%%%%%%
\section{The charge-cocharge relation}
\label{sec:relation}

\begin{definition}
For $\sigma, \tau \in \Sn$, we write $\sigma \to \tau$ if the entries of the vector
\[ w = \cochv(\sigma) + \chv(\tau) \]
are all distinct.
\end{definition}

Lemma~\ref{lem:sum-ch-coch} implies $\sigma\to\sigma$, so the arrow relation is reflexive.

\begin{lemma}\label{lem:shift}
Let $\sigma,\tau\in S_n$. If $\sigma \to \tau$, then $w = \cochv(\sigma) + \chv(\tau)$ satisfies
\[ \sum_{j=1}^{n} w_j = \tbinom{n}{2} - \ch(\sigma) + \ch(\tau). \]
In particular, $\ch(\sigma)\le\ch(\tau)$, with equality if and only if $w$ is a permutation of $\{0,1,\dots,n-1\}$.
\end{lemma}
\begin{proof}
By Lemma~\ref{lem:sum-ch-coch}, $\coch(\sigma) = \binom{n}{2} - \ch(\sigma)$, and so
\[  \sum_{j=1}^{n} w_j = \coch(\sigma) + \ch(\tau) = \tbinom{n}{2} - \ch(\sigma) + \ch(\tau). \]
On the other hand, the entries of $w$ are $n$ distinct nonnegative integers, so 
\[ \sum_{j=1}^{n} w_j \ge 0+1+\dots+(n-1) = \tbinom{n}{2}, \] 
with equality if and only if $\{w_1,\dots,w_n\} = \{0,1,\dots,n-1\}$. Thus $\ch(\tau) - \ch(\sigma) = \sum w_j - \binom{n}{2}\ge 0$, with equality precisely when $w$ is a permutation of $\{0,1,\dots,n-1\}$.
\end{proof}

\begin{example}\label{ex:arrow}
For $\sigma=\perm{3,7,1,5,8,2,6,4}$, there are $24$ permutations $\tau\ne\sigma$ with $\sigma\to\tau$. One of them is $\tau=\perm{1,2,3,6,8,4,7,5}$. Indeed, since $\cochv(\sigma)=(1,3,0,2,3,0,2,1)$ and $\chv(\tau)=(0,1,2,4,5,3,5,4)$, we have
\[ w=\cochv(\sigma)+\chv(\tau)=(1,4,2,6,8,3,7,5), \]
whose entries are all distinct. Here $\ch(\sigma)=\binom{8}{2}-\coch(\sigma)=28-12=16$ and $\ch(\tau)=24$, in agreement with Lemma~\ref{lem:shift}. For $20$ of the $24$ permutations $\tau$ with $\sigma\to\tau$, the entries of $w$ form a set of $8$ consecutive integers, as in the above example; we will return to this in Section~\ref{sec:stronger_relation}.
\end{example}

For $n\le 3$, the only instances of $\sigma\to\tau$ are the trivial ones $\sigma\to\sigma$. For $n=4$, there are exactly eight pairs $\sigma\to\tau$ with $\sigma\ne\tau$, namely
\begin{equation}\label{eqn:n4arrows}
\begin{gathered}
 1324\to3412,\quad 3241\to4123,\quad 2413\to1234,\quad 4132\to2341,\\
 4321\to3142,\quad 3214\to1423,\quad 2143\to4231,\quad 1432\to2314.
\end{gathered}
\end{equation}
Each arrow in the second column is obtained from the one to its left by moving the first entry of both permutations to the end, and similarly for the other columns. As we will see in Proposition~\ref{prop:cyclage}, this rotational pattern is not a coincidence.

\begin{lemma}\label{lem:symmetries}
Let $\sigma,\tau\in S_n$. If $\sigma \to \tau$, then $\tau^r \to \sigma^r$, $\tau^c \to \sigma^c$, and $\sigma^{rc} \to \tau^{rc}$.
\end{lemma}
\begin{proof}
Since $\sigma \to \tau$, the entries of the vector $w = \cochv(\sigma) + \chv(\tau)$ are all distinct. By \eqref{eq:reverse}, we have
\[ \cochv(\tau^r) + \chv(\sigma^r) = \chv(\tau)^r + \cochv(\sigma)^r = \big[\cochv(\sigma) + \chv(\tau)\big]^r = w^r. \]
Since the entries of $w$ are distinct, so are those of $w^r$, hence $\tau^r \to \sigma^r$.

Let $M_1=\max(\chv(\tau))$ and $M_2=\max(\cochv(\sigma))$. By \eqref{eq:complement}, we have
\begin{align*}
   \cochv(\tau^c) + \chv(\sigma^c) &= \cochv(\tau^c) + \chv(\tau) + \cochv(\sigma) + \chv(\sigma^c) -  \chv(\tau) - \cochv(\sigma) \\
   &= M_1\cdot \mathbf{1} + M_2\cdot \mathbf{1} - w \\
   &=(M_1+M_2-w_1,\dots, M_1+M_2-w_n),
\end{align*}
whose entries are all distinct since those of $w$ are. Hence $\tau^c \to \sigma^c$.

Finally, the relation $\sigma^{rc} \to \tau^{rc}$ is a direct consequence of the previous two.
\end{proof}

\begin{proposition}[Cyclage invariance] \label{prop:cyclage}
Let $\sigma,\tau\in S_n$ be such that $\sigma\to\tau$. If $\varrho$ is the permutation $\varrho = 2\,3\cdots n\,1$, then $\sigma\circ\varrho\to\tau\circ\varrho$.
\end{proposition}
\begin{proof}
Let $\cochv(\sigma) = (\bar c_1,\bar c_2,\dots,\bar c_n)$ and $\chv(\tau) = (c_1,c_2,\dots,c_n)$. Since $(\sigma\circ\varrho)(n)=\sigma(1)$ and $(\sigma\circ\varrho)(i) = \sigma(i+1)$ if $1\le i<n$, we have
\[  \cochv(\sigma\circ\varrho) = 
	\begin{cases} 
	 (\bar c_2,\dots,\bar c_n,\bar c_1-1) &\text{if } \sigma(1)>1,\\
	 (\bar c_2+1,\dots,\bar c_n+1,0) &\text{if } \sigma(1)=1.
	\end{cases}
\]
Note that $\sigma(1)>1$ implies $\bar c_1\ge 1$. Similarly,
\[  \chv(\tau\circ\varrho) = 
	\begin{cases} 
	 (c_2,\dots,c_n,c_1+1) &\text{if } \tau(1)>1,\\
	 (c_2-1,\dots,c_n-1,0) &\text{if } \tau(1)=1,
	\end{cases}
\]
and $\tau(1)=1$ implies $c_1=0$ and $c_i\ge 1$ for every $i>1$. 

Therefore, if $\sigma(1)=\tau(1)=1$ or if $\sigma(1)>1$ and $\tau(1)>1$, then
\[ \tilde w = \cochv(\sigma\circ\varrho) + \chv(\tau\circ\varrho) = (\bar c_2+c_2,\dots, \bar c_n+c_n, \bar c_1+c_1). \]
Since $\tilde w$ is just a rearrangement of $w = \cochv(\sigma) + \chv(\tau)$, its entries are all distinct, and so $\sigma\circ\varrho\to\tau\circ\varrho$. 

For the remaining two cases, we have
\[ \tilde w = (\bar c_2+c_2,\dots, \bar c_n+c_n, \bar c_1+c_1)\pm \mathbf{1}. \]
Also in these cases, the entries of the vector $\tilde w$ are all distinct. Hence $\sigma\circ\varrho\to\tau\circ\varrho$.
\end{proof}

\begin{lemma}\label{lem:value-shift}
For $\tau\in\Sn$ and $0<m<n$, we have $\varrho^m\circ\tau\not\to\tau$.
\end{lemma}
\begin{proof}
Let $\sigma=\varrho^m\circ\tau$ and $k=n-m$. Since $\sigma\circ\varrho^j=\varrho^m\circ(\tau\circ\varrho^j)$, by Proposition~\ref{prop:cyclage} we may assume $\tau(n)=1$. Let $c_v$ and $\bar c_v$ be the charge and cocharge labels of the value $v$ in $\tau$, so that $c_v+\bar c_v=v-1$, and recall that $\bar c_v$ is the number of $j\in\{2,\dots,v\}$ with $\pos_\tau(j)<\pos_\tau(j-1)$.

The permutation $\sigma$ is obtained from $\tau$ by replacing each value $v\le k$ with $v+m$ and each value $v>k$ with $v-k$. Hence the cocharge label of $v-k$ in $\sigma$ is $\bar c_v-\bar c_{k+1}$ for $v>k$, and the cocharge label of $v+m$ in $\sigma$ is $\bar c_v+\bar c_n-\bar c_{k+1}$ for $v\le k$; here the term $\bar c_n-\bar c_{k+1}$ is the cocharge label of $m+1$ in $\sigma$, which only receives contributions from the values $2,\dots,m$ of $\sigma$ because $m+1$ sits at position $n$. Therefore, the entry of $w=\cochv(\sigma)+\chv(\tau)$ at the position of the value $v$ in $\tau$ equals
\[ v-1+\bar c_n - \bar c_{k+1} \;\text{ if } v\le k \;\text{ and }\; v-1-\bar c_{k+1} \;\text{ if } v>k. \]
These entries form the intervals $A=[a,a+k-1]$ and $B=[b,b+m-1]$, where $a=\bar c_n-\bar c_{k+1}$ and $b=k-\bar c_{k+1}$, so that $a-b=\bar c_n-k$. Since $\tau\ne\id_n$ (recall that $\tau(n)=1$), we have $1\le\bar c_n\le n-1$. If $\bar c_n\ge k$, then $b\le a\le b+m-1$, so $a\in A\cap B$. If $\bar c_n<k$, then $a<b\le a+k-1$, so $b\in A\cap B$. In either case, the vector $w$ has a repeated entry and therefore $\sigma\not\to\tau$.
\end{proof}

\begin{lemma}\label{lem:samePos1}
Let $\sigma,\tau\in S_n$ be such that $\sigma\to\tau$ and $\pos_\sigma(1)=\pos_\tau(1)$. If $\sigma'$ and $\tau'$ are the permutations in $S_{n-1}$ obtained by removing entry $1$ from $\sigma$ and $\tau$, respectively, then $\sigma'\to\tau'$.
\end{lemma}
\begin{proof}
Let $\hat\sigma$ and $\hat\tau$ be the permutations obtained from $\sigma$ and $\tau$ by repeated rotations (using an appropriate power of $\varrho=2\,3\,\cdots\,n\,1$) until entry $1$ is in the last position, so $\hat\sigma(n)=\hat\tau(n)=1$. In particular, $\cochv(\hat\sigma)_n = \chv(\hat\tau)_n=0$ and $\cochv(\hat\sigma)_i\ge 1$ for every $i<n$. 

By the cyclage invariance, we have $\hat\sigma\to\hat\tau$. If $\hat\sigma'$ and $\hat\tau'$ are the permutations obtained by removing entry $1$ from $\hat\sigma$ and $\hat\tau$, then
\[ \cochv(\hat\sigma') = (\cochv(\hat\sigma)_1-1, \dots, \cochv(\hat\sigma)_{n-1}-1) \;\text{ and }\;
   \chv(\hat\tau') = (\chv(\hat\tau)_1, \dots, \chv(\hat\tau)_{n-1}). \]
Therefore, if $\hat w = \cochv(\hat\sigma) + \chv(\hat\tau)$, then
\[ \cochv(\hat\sigma') + \chv(\hat\tau') = (\hat w_1 - 1, \dots, \hat w_{n-1}-1). \]
Since $\hat\sigma\to\hat\tau$, the entries of $\hat w$ are all distinct. Thus the entries of $\cochv(\hat\sigma') + \chv(\hat\tau')$ are all distinct, hence $\hat\sigma' \to \hat\tau'$. As $\hat\sigma'$ and $\hat\tau'$ are rotations of $\sigma'$ and $\tau'$, the cyclage invariance implies $\sigma' \to \tau'$.
\end{proof}

\begin{theorem}\label{thm:acyclicity}
Let $\sigma_1, \dots, \sigma_\ell\in S_n$. If $\sigma_1\to\cdots\to \sigma_\ell\to \sigma_1$, then $\sigma_1=\cdots=\sigma_\ell$.
\end{theorem}
\begin{proof}
We proceed by induction on $n$. The case $n=1$ is trivial.

Suppose $\sigma_1\to\cdots\to\sigma_\ell\to\sigma_1$ and assume (without loss of generality, replacing each $\sigma_i$ by $\sigma_i\circ\varrho^j$ for a suitable $j$ and using the cyclage invariance) that $\sigma_1(n)=1$. By Lemma~\ref{lem:shift}, we have $\ch(\sigma_1)\le\ch(\sigma_2)\le\cdots\le\ch(\sigma_\ell)\le\ch(\sigma_1)$, hence all the $\sigma_i$ have the same total charge. By the equality case of Lemma~\ref{lem:shift}, for each edge $\sigma_i\to\sigma_{i+1}$ (indices mod $\ell$), the vector $w^{(i)}=\cochv(\sigma_i)+\chv(\sigma_{i+1})$ is a permutation of $\{0,1,\dots, n-1\}$. 

Now, $\sigma_1(n)=1$ implies $\cochv(\sigma_1)_n=0$ and $\cochv(\sigma_1)_j>0$ for every $j<n$. Since $w^{(1)}$ contains the entry $0$ and $w^{(1)}_j\ge\cochv(\sigma_1)_j>0$ for every $j<n$, we must have $w^{(1)}_n=0$, so $\chv(\sigma_2)_n = 0$ which implies $\sigma_2(n)=1$. Inductively, if $\sigma_i(n)=1$, then $\cochv(\sigma_i)_n=0$ and $\cochv(\sigma_i)_j>0$ for every $j<n$. Since $w^{(i)}$ contains the entry $0$, the same argument gives $\chv(\sigma_{i+1})_n = 0$ and therefore $\sigma_{i+1}(n)=1$. In conclusion, $\sigma_1(n)=\sigma_2(n)=\cdots=\sigma_\ell(n)=1$.

Since all permutations in the cycle share the same position of value $1$, Lemma~\ref{lem:samePos1} gives a cycle $\sigma_1'\to\sigma_2'\to\cdots\to\sigma_\ell'\to\sigma_1'$ in $S_{n-1}$. By induction, $\sigma_1'=\cdots=\sigma_\ell'$. Inserting $1$ at the end of each $\sigma_i'$, we conclude $\sigma_1=\cdots=\sigma_\ell$.
\end{proof}

By Lemma~\ref{lem:shift}, the relation $\sigma\to\tau$ is compatible with the total charge in the sense that $\ch$ is nondecreasing along arrows. The residue classes of the total charge modulo $n$ will also play a role in what follows. For $\kappa\in\{0,1,\dots,n-1\}$, let
\[ \Sn^{(\kappa)} = \{\sigma\in\Sn : \ch(\sigma)\equiv \kappa \!\!\pmod n\}. \]

\begin{lemma}\label{lem:cyclage-shift}
For $\varrho = 2\,3\cdots n\,1$ and every $\sigma\in\Sn$, we have $\ch(\sigma\circ\varrho)\equiv\ch(\sigma)+1\pmod n$.
\end{lemma}
\begin{proof}
As shown in the proof of Proposition~\ref{prop:cyclage}, if $\chv(\sigma)=(c_1,\dots,c_n)$, then
\[  \chv(\sigma\circ\varrho) = 
	\begin{cases} 
	 (c_2,\dots,c_n,c_1+1) &\text{if } \sigma(1)>1,\\
	 (c_2-1,\dots,c_n-1,0) &\text{if } \sigma(1)=1.
	\end{cases}
\]
Summing entries, we get $\ch(\sigma\circ\varrho)=\ch(\sigma)+1$ if $\sigma(1)>1$, and $\ch(\sigma\circ\varrho)=\ch(\sigma)-(n-1)$ if $\sigma(1)=1$ (using $c_1=0$). Both cases give $\ch(\sigma\circ\varrho) \equiv \ch(\sigma)+1 \!\pmod{n}$.
\end{proof}

Since $\varrho^n=\id_n$, Proposition~\ref{prop:cyclage} and Lemma~\ref{lem:cyclage-shift} give the following.

\begin{corollary}\label{cor:residue-isom}
The mapping $\sigma\mapsto\sigma\circ\varrho$ is an automorphism of $(\Sn,\to)$ that maps $\Sn^{(\kappa)}$ onto $\Sn^{(\kappa+1)}$ for every $\kappa$ \textup{(}indices \textup{mod} $n$\textup{)}. In particular, for any $\kappa,\kappa'$, the map $\sigma\mapsto\sigma\circ\varrho^{\kappa'-\kappa}\!:\Sn^{(\kappa)}\to\Sn^{(\kappa')}$ is a bijection that preserves the arrow relation.
\end{corollary}

\begin{proposition}\label{prop:cyclic-catalan}
Let $G_n$ be the set of permutations $\sigma\in\Sn$ whose charge vector $\chv(\sigma)$ satisfies
\[ \chv(\sigma)_1\le \chv(\sigma)_n \;\text{ and }\; \chv(\sigma)_{i+1}\le \chv(\sigma)_i + 1 \;\text{ for } 1\le i\le n-1. \]
Then $\abs{G_n}=\binom{2n-2}{n-1}$, and $\abs{G_n\cap\Sn^{(\kappa)}} = C_{n-1}$ for every $\kappa\in\{0,1,\dots,n-1\}$.
\end{proposition}

\begin{proof}
Let $\chv(\sigma) = (c_1,c_2,\dots,c_n)$ and set $c_{n+1}=c_1+1$. The condition $c_1\le c_n$ is equivalent to $c_{n+1}\le c_n+1$, so the two conditions say that $c_{i+1}-c_i\le 1$ for $1\le i\le n$, i.e., the sequence $c_1,\dots,c_n,c_1+1$ never increases by more than $1$. By the formulas for $\chv(\sigma\circ\varrho)$ in the proof of Proposition~\ref{prop:cyclage}, this property is preserved by $\sigma\mapsto\sigma\circ\varrho$. Indeed, if $\sigma(1)>1$, the new sequence is $c_2,\dots,c_n,c_1+1,c_2+1$, whose consecutive differences are those of the original sequence. If $\sigma(1)=1$, then $c_1=0$ and the new sequence is $c_2-1,\dots,c_n-1,0,c_2$; its internal differences are unchanged, the difference $0-(c_n-1)$ is nonpositive since $c_n\ge 1$, and the last difference $c_2-0\le 1$ is equivalent to $c_2\le c_1+1$. Thus $G_n$ is a union of cyclage orbits.

Each orbit has $n$ elements, exactly one of which has $1$ in the last position, and by Lemma~\ref{lem:cyclage-shift} it meets each class $\Sn^{(\kappa)}$ exactly once. If $\sigma(n)=1$ and $\sigma'\in S_{n-1}$ is obtained by removing this entry and reducing, then $\chv(\sigma)=(\chv(\sigma'),0)$, and $\sigma\in G_n$ if and only if $\chv(\sigma')$ is a Catalan word. By Corollary~\ref{cor:catalan-words}, there are $C_{n-1}$ such orbits, which gives both claims.
\end{proof}

We end the section with a connection between the arrow relation and separability.

\begin{proposition}\label{prop:non-separable}
Let $\sigma, \tau \in S_n$. If $\sigma\to \tau$ and $\sigma\ne\tau$, then $\sigma \circ \tau^{-1}$ is not separable. 
\end{proposition}

\begin{proof}
We will show by induction on $n$ that if $\sigma\to\tau$ and $\pi=\sigma\circ\tau^{-1}$ is separable, then $\sigma=\tau$. For $n=1$ there is nothing to prove, so let $n\ge 2$ and suppose $\sigma\to\tau$ with $\pi$ separable. Then $\pi$ can be written as $\pi=\pi_0\oplus\pi_1$ or $\pi=\pi_0\ominus\pi_1$, where $\pi_0\in S_k$ and $\pi_1\in S_m$ are separable and $k+m=n$.

For $i\in\{1,\dots,k\}$, let $v_i=\tau^{-1}(i)$, and let $A=\{v_1,\dots,v_k\}$ and $B=\{1,\dots,n\}\setminus A$. For a set $X$ of positions, we let $\sigma_X$ and $\tau_X$ denote the reductions of the restrictions of $\sigma$ and $\tau$ to $X$ (written in one-line notation). Since $\pi\circ\tau = \sigma$, we have $\sigma(v_i)=\pi(i)$, so $\sigma$ takes the values $\pi(1),\dots,\pi(k)$ on $A$. If $\pi=\pi_0\oplus\pi_1$, these are the values $1,\dots,k$ and $\sigma_A\circ\tau_A^{-1}=\pi_0$; if $\pi=\pi_0\ominus\pi_1$, these are the values $m+1,\dots,n$ and again $\sigma_A\circ\tau_A^{-1}=\pi_0$. Similarly, $\sigma_B\circ\tau_B^{-1}=\pi_1$ in both cases.

Let $w=\cochv(\sigma)+\chv(\tau)$. By definition, the charge labels of the values $1,\dots,k$ in $\tau$ depend only on the relative positions of these values, so for $i\in A$ the entry $\chv(\tau)_i$ coincides with the corresponding entry of $\chv(\tau_A)$. On the other hand, the charge label of each value $a>k$ in $\tau$ is the label of $k+1$ plus the number of $j\in\{k+2,\dots,a\}$ such that $\pos_\tau(j)>\pos_\tau(j-1)$, so for $i\in B$ the entry $\chv(\tau)_i$ coincides with the corresponding entry of $\chv(\tau_B)$ up to an additive constant. The same is true for $\cochv(\sigma)$ on $A$ and on $B$, since $\sigma$ takes either the $k$ smallest or the $k$ largest values on $A$. Therefore, the restriction of $w$ to the set $A$ equals $\cochv(\sigma_A)+\chv(\tau_A)$ up to an additive constant, and likewise for $B$. Since the entries of $w$ are all distinct, so are those of $\cochv(\sigma_A)+\chv(\tau_A)$ and of $\cochv(\sigma_B)+\chv(\tau_B)$. In other words, $\sigma_A\to\tau_A$ and $\sigma_B\to\tau_B$, which by the inductive hypothesis give $\sigma_A=\tau_A$ and $\sigma_B=\tau_B$, that is, $\pi_0=\id_k$ and $\pi_1=\id_m$. If $\pi=\pi_0\oplus\pi_1$, then $\pi=\id_n$ and $\sigma=\tau$.

If $\pi=\pi_0\ominus\pi_1=\id_k\ominus\id_m$, then $\pi(i)=i+m$ for $i\le k$ and $\pi(i)=i-k$ for $i>k$, that is, $\pi=\varrho^m$. Hence $\sigma=\pi\circ\tau=\varrho^m\circ\tau$ with $0<m<n$, and Lemma~\ref{lem:value-shift} gives $\sigma\not\to\tau$, contradicting our assumption. Therefore, only the case $\pi=\id_n$ is possible, and we get $\sigma=\tau$.
\end{proof}

\begin{remark}
Writing $\pi = \sigma\circ\tau^{-1}$ as $\sigma = \pi\circ\tau$, the above proposition says that if $\sigma\to\tau$ and $\sigma\not=\tau$, then $\sigma$ can be obtained from $\tau$ by a relabeling of values with a permutation that contains a $2413$ or a $3142$ pattern. Looking at the complete list of nontrivial relations provided in \eqref{eqn:n4arrows}, one can easily verify that every pair $\sigma\to\tau$ satisfies either $\sigma\circ\tau^{-1}=2413$ (pairs in the first row) or $\sigma\circ\tau^{-1}=3142$ (pairs in the second row). In every case, we have $\sigma = \pi\circ \tau$ with $\pi\in\{2413,3142\}$.
\end{remark}

%%%%%%%%%%%%%%%%%%%%%%%%%%%%%%%%%%%%%%%%%%%%%%%%%%%%
\section{A stronger charge-cocharge relation}
\label{sec:stronger_relation}

We now consider a refinement of the arrow relation in which the entries of $\cochv(\sigma) + \chv(\tau)$ are required to be distinct and, in addition, form a contiguous interval.

\begin{definition}
For $\sigma, \tau \in \Sn$, we write $\sigma \two \tau$ if the entries of the vector
\[ w = \cochv(\sigma) + \chv(\tau) \]
are all distinct and $\max(w) - \min(w) = n - 1$.
\end{definition}

The condition that $w$ has $n$ distinct entries spanning an interval of length $n-1$ is equivalent to saying that, after shifting by $\min(w)$, the vector $w$ is a permutation of $\{0, 1, \ldots, n-1\}$. Clearly, $\sigma\two\tau$ implies $\sigma\to\tau$, and Lemma~\ref{lem:sum-ch-coch} implies $\sigma\two\sigma$, so the relation $\two$ is reflexive.

\begin{lemma}\label{lem:shift-strong}
Let $\sigma,\tau\in S_n$. If $\sigma \two \tau$, then the minimum entry of $w = \cochv(\sigma) + \chv(\tau)$ is
\[ m = \frac{\ch(\tau) - \ch(\sigma)}{n}. \]
\end{lemma}
\begin{proof}
The entries of $w$ are the elements of $\{m, m+1, \ldots, m+n-1\}$ for some integer $m\ge 0$, so $\sum w_j = nm + \binom{n}{2}$. By Lemma~\ref{lem:shift}, $\sum w_j = \binom{n}{2} - \ch(\sigma) + \ch(\tau)$. Thus $nm = \ch(\tau) - \ch(\sigma)$.
\end{proof}

\begin{corollary}\label{cor:charge-mod-n}
If $\sigma,\tau\in S_n$ and $\sigma \two \tau$, then $\ch(\tau) \equiv \ch(\sigma) \pmod{n}$.
\end{corollary}

In other words, the relation $\sigma\two\tau$ can only hold between permutations in the same residue class $\Sn^{(\kappa)}$ of total charge modulo $n$. This is not the case for the weaker relation $\sigma\to\tau$. 

\begin{example}
Let $\sigma=\perm{3,7,1,5,8,2,6,4}$ be as in Example~\ref{ex:arrow}. For $\tau=\perm{1,2,3,6,8,4,7,5}$, the vector $w=(1,4,2,6,8,3,7,5)$ is a permutation of $\{1,\dots,8\}$, so $\sigma\two\tau$ with $\min(w)=1=\frac{24-16}{8}$, as predicted by Lemma~\ref{lem:shift-strong}. In total, $\sigma\two\tau$ holds for $20$ of the $24$ permutations $\tau\ne\sigma$ with $\sigma\to\tau$: $16$ of them have $\ch(\tau)=16$ and the other $4$ have $\ch(\tau)=24$, both $\equiv 0\!\pmod 8$.

On the other hand, for $\tau'=\perm{4,8,1,5,6,2,3,7}$ we have $\chv(\tau')=(2,5,0,3,4,1,2,5)$ and
\[ \cochv(\sigma)+\chv(\tau')=(3,8,0,5,7,1,4,6), \]
whose entries are distinct but do not form a set of consecutive integers. Thus $\sigma\to\tau'$ but $\sigma\not\two\tau'$. Note that $\ch(\tau')=22\not\equiv 0\!\pmod 8$.
\end{example}

The two relations agree when the total charges coincide. Indeed, by Lemma~\ref{lem:shift}, if $\sigma\to\tau$ and $\ch(\sigma) = \ch(\tau)$, then $w$ is a permutation of $\{0,1,\dots,n-1\}$, so $\sigma\two\tau$. However, in general, $\sigma\to\tau$ and $\ch(\sigma)\equiv\ch(\tau)\!\pmod n$ do not imply $\sigma\two\tau$. For instance, 
\[ \perm{2,4,6,1,3,5}\to\perm{4,5,6,1,2,3} \;\text{ with } w=(3,5,7,0,2,4), \]
but $\perm{2,4,6,1,3,5}\not\two\perm{4,5,6,1,2,3}$ since $\max(w)-\min(w)=7>5$.

Since $\two$ is contained in $\to$, it inherits the acyclicity of Theorem~\ref{thm:acyclicity}.

The symmetries of Section~\ref{sec:relation} carry over to the stronger relation.

\begin{proposition}\label{prop:strong-symmetries}
Let $\sigma,\tau\in S_n$ be such that $\sigma\two\tau$. Then:
\begin{enumerate}[label=\textup{(\roman*)}]
\item $\tau^r \two \sigma^r$, $\tau^c \two \sigma^c$, and $\sigma^{rc} \two \tau^{rc}$.
\item $\sigma\circ\varrho\two\tau\circ\varrho$, where $\varrho = 2\,3\cdots n\,1$.
\item If $\pos_\sigma(1)=\pos_\tau(1)$, and $\sigma',\tau'\in S_{n-1}$ are obtained by removing entry $1$ from $\sigma$ and $\tau$, then $\sigma'\two\tau'$.
\end{enumerate}
\end{proposition}
\begin{proof}
Let $w = \cochv(\sigma) + \chv(\tau)$, which is a permutation of $\{m,m+1,\dots,m+n-1\}$ for some $m\ge 0$. 

For (i), the proof of Lemma~\ref{lem:symmetries} shows that 
\[ \cochv(\tau^r) + \chv(\sigma^r) = w^r \;\text{ and }\; \cochv(\tau^c) + \chv(\sigma^c) = (M_1+M_2)\cdot\mathbf{1} - w,\]
and both of these vectors are permutations of a set of $n$ consecutive integers. The case of $\sigma^{rc}$ follows from the other two.

For (ii), the proof of Proposition~\ref{prop:cyclage} shows that $\cochv(\sigma\circ\varrho) + \chv(\tau\circ\varrho)$ is a rearrangement of either $w$ or $w\pm\mathbf{1}$, which are again permutations of a set of $n$ consecutive integers.

For (iii), we follow the proof of Lemma~\ref{lem:samePos1}. By (ii), we may assume $\sigma(n)=\tau(n)=1$, so that $w_n = \cochv(\sigma)_n + \chv(\tau)_n = 0$ and thus $m=0$. Then $\cochv(\sigma') + \chv(\tau') = (w_1-1,\dots,w_{n-1}-1)$ is a permutation of $\{0,1,\dots,n-2\}$, hence $\sigma'\two\tau'$.
\end{proof}

\begin{corollary}\label{cor:residue-isom-strong}
For any $\kappa,\kappa'$, the map $\sigma\mapsto\sigma\circ\varrho^{\kappa'-\kappa}:\Sn^{(\kappa)}\to\Sn^{(\kappa')}$ is an isomorphism between $(\Sn^{(\kappa)},\two)$ and $(\Sn^{(\kappa')},\two)$.
\end{corollary}
\begin{proof}
By Lemma~\ref{lem:cyclage-shift} and Proposition~\ref{prop:strong-symmetries}(ii), as for Corollary~\ref{cor:residue-isom}, the map is a bijection that preserves the relation $\two$. Its inverse $\sigma\mapsto\sigma\circ\varrho^{\kappa-\kappa'}$ preserves $\two$ for the same reason.
\end{proof}

We end this section with an algebraic interpretation of the relations $\to$ and $\two$ in terms of the monomials $x^{\chv(\sigma)}$ and $x^{\cochv(\sigma)}$ of Proposition~\ref{prop:GS}.

\begin{remark}
For $h,k\in\mathbb{C}[x^{\pm}]$, let $\langle h,k\rangle=\partial_{w_0}(hk)$. If $w=\cochv(\sigma)+\chv(\tau)$, then
\[ \big\langle x^{\cochv(\sigma)},x^{\chv(\tau)}\big\rangle = a_w/a_\delta, \] 
which vanishes unless $\sigma\to\tau$. In that case, sorting $w$ in decreasing order gives $\lambda+\delta$ for a unique partition $\lambda$ with $|\lambda|=\ch(\tau)-\ch(\sigma)$, and $a_w/a_\delta=\pm s_\lambda(x_1,\dots,x_n)$. Thus $\to$ is the support of the Gram matrix between the $\Lambda$-bases $\{x^{\cochv(\sigma)}\}$ and $\{x^{\chv(\tau)}\}$ of $\mathbb{C}[x^{\pm}]$, and Theorem~\ref{thm:acyclicity} says that this matrix is triangular, with diagonal entries $\pm1$, for any linear extension of the DAG. Moreover, $\sigma\two\tau$ holds exactly when $\lambda=(m^n)$, that is, when the Gram entry is the unit $\pm e_n^{\,m}$ with $e_n=x_1\cdots x_n$. For $n=4$, four of the eight arrows in \eqref{eqn:n4arrows} have entry $\pm1$ and the other four have entry $\pm e_4$.
\end{remark}

%%%%%%%%%%%%%%%%%%%%%%%%%%%%%%%%%%%%%%%%%%%%%%%%%%%%
\section{DAG structures}
\label{sec:dag}

By Theorem~\ref{thm:acyclicity}, the relation $\to$ (and hence also $\two$) has no nontrivial cycles. In this section, we show that the residue classes $\Sn^{(\kappa)}$ all have the same size, and we describe the resulting DAG structures.

\begin{definition}
For $\sigma\in S_{n-1}$ and $k\in\{1,\dots,n\}$, we let $\sigma_{n\uparrow k}$ denote the permutation in $\Sn$ obtained by inserting $k$ into the last position of $\sigma$. That is,
\[ \sigma_{n\uparrow k}(i) = 
	\begin{cases}
	\sigma(i) &\text{if } i<n \text{ and } \sigma(i)<k, \\
	\sigma(i)+1 &\text{if } i<n \text{ and } \sigma(i)\ge k, \\
	k &\text{if } i = n.
	\end{cases} 
\]
\end{definition}

For $\sigma\in S_{n-1}$ we call $k\in\{1,\dots,n\}$ a \emph{charge step} of $\sigma$ if $k=1$, $k=n$, or $\pos_\sigma(k)>\pos_\sigma(k-1)$, and a \emph{cocharge step} otherwise.

\begin{lemma}\label{lem:insertion}
Let $\sigma\in S_{n-1}$ and let $u_j = \chv(\sigma)_{\pos_\sigma(j)}$ denote the charge label of the value $j$ in $\sigma$. For $k\in\{1,\dots,n\}$, we have
\[ \ch(\sigma_{n\uparrow k}) - \ch(\sigma) =
   \begin{cases}
   0 & \text{if } k=1, \\
   u_{k-1}+1 & \text{if $k>1$ is a charge step}, \\
   u_{k-1}+1+n-k & \text{if $k$ is a cocharge step}.
   \end{cases} \]
\end{lemma}
\begin{proof}
The permutation $\sigma_{n\uparrow 1}$ has the $1$ at position $n$ and receives charge $0$. Value $2$ (which was value $1$ in $\sigma$) is to the left of $1$, so it also receives charge $0$. From there on, the process for assigning values to the charge of  $\sigma_{n\uparrow 1}$ follows the same increments as the process for the charge of $\sigma$, so all existing charge labels are the same. In other words, $\ch(\sigma_{n\uparrow 1}) = \ch(\sigma)$.

For $k>1$, the values $1, \dots, k-1$ occupy the same positions in $\sigma_{n\uparrow k}$ as in $\sigma$, so their charge labels are unchanged, and the value $k$, which sits in the last position, lies to the right of $k-1$ and receives the charge label $u_{k-1}+1$. If $k=n$, there are no further values, so $\ch(\sigma_{n\uparrow n})=\ch(\sigma)+u_{n-1}+1$.

If $1<k<n$, then the value $k+1$ in $\sigma_{n\uparrow k}$ (value $k$ of $\sigma$) lies to the left of $k$, so its charge label is $u_{k-1}+1$, and from there on the labels of $k+2,\dots,n$ follow the same increments as those of $k+1,\dots,n-1$ in $\sigma$. If $k$ is a charge step, then $u_{k-1}+1=u_k$, so the labels of $k+1,\dots,n$ coincide with those of $k,\dots,n-1$ in $\sigma$, and the total charge increases only by $u_{k-1}+1$. If $k$ is a cocharge step, then $u_{k-1}=u_k$, so each of the $n-k$ values $k+1,\dots,n$ has a label one larger than its counterpart in $\sigma$, and the total charge increases by $u_{k-1}+1+(n-k)$.
\end{proof}

\begin{proposition}\label{prop:insertion}
For $\sigma\in S_{n-1}$, the total charges $\ch(\sigma_{n\uparrow 1}),\dots,\ch(\sigma_{n\uparrow n})$ are the $n$ distinct elements of the set $\{ \ch(\sigma), \ch(\sigma)+1,\dots, \ch(\sigma)+n-1\}$. Moreover, if we let $m$ be the largest integer such that $\pos_\sigma(1) < \pos_\sigma(2) < \cdots < \pos_\sigma(m)$, then $\ch(\sigma_{n\uparrow k}) = \ch(\sigma)+n-1$ exactly when $k = m+1$.
\end{proposition}
\begin{proof}
Let $u_j=\chv(\sigma)_{\pos_\sigma(j)}$ and $v_j=\cochv(\sigma)_{\pos_\sigma(j)}$ be the charge and cocharge labels of the value $j$ in $\sigma$, so that $u_j+v_j=j-1$. If $1<k<n$ is a charge step, then $u_k=u_{k-1}+1$, and if $k$ is a cocharge step, then $v_k=v_{k-1}+1$ and $u_{k-1}=k-2-v_{k-1}=k-1-v_k$. Hence Lemma~\ref{lem:insertion} reads
\[ \ch(\sigma_{n\uparrow k})-\ch(\sigma)=
 \begin{cases}
   u_k & \text{if $k$ is a charge step and } k<n,\\
   u_{n-1}+1 & \text{if } k=n,\\
   n-v_k & \text{if $k$ is a cocharge step.}
 \end{cases} \]
Now, $u_j$ starts at $u_1=0$ and increases by one exactly at the charge steps $1<j<n$, while $v_j$ starts at $v_1=0$ and increases by one exactly at the cocharge steps. So, if there are $c$ charge steps and $d=n-c$ cocharge steps, the differences $\ch(\sigma_{n\uparrow k})-\ch(\sigma)$ take the values $0,1,\dots,c-1$ over the charge steps and the values $n-1,n-2,\dots,n-d$ over the cocharge steps, each value exactly once. Together these are $0,1,\dots,n-1$.

Finally, the value $n-1$ is attained at the cocharge step $k$ with $v_k=1$, that is, at the smallest $k$ with $\pos_\sigma(k)<\pos_\sigma(k-1)$, which is $k=m+1$. If there is no cocharge step, then $\sigma=\id_{n-1}$, $m=n-1$, and $n-1=u_{n-1}+1$ is attained at $k=n=m+1$.
\end{proof}

Recall that we earlier defined $\Sn^{(\kappa)} = \{\sigma\in\Sn : \ch(\sigma)\equiv \kappa \!\!\pmod n\}$.

\begin{proposition}\label{prop:equal-classes}
For $\kappa\in \{0,1,\dots,n-1\}$, we have $\abs{\Sn^{(\kappa)}} = (n-1)!$.
\end{proposition}
\begin{proof}
Let $\kappa\in \{0,1,\dots,n-1\}$. Proposition~\ref{prop:insertion} implies that for each permutation $\sigma \in S_{n-1}$, there is a unique $k \in \{1, \ldots, n\}$ such that 
\[ \ch(\sigma_{n\uparrow k}) \equiv \kappa \pmod{n}. \]
Thus the map
\[ \sigma \mapsto \sigma_{n\uparrow k}: S_{n-1} \to S_n^{(\kappa)} \]
is well defined and bijective. The inverse is defined by removing the last entry and reducing. Therefore, $\abs{S_n^{(\kappa)}} = \abs{S_{n-1}} = (n-1)!$ for every $\kappa$.
\end{proof}

Via the identity $\ch(\sigma)=\mathrm{maj}((\sigma^{-1})^r)$ (Prop.~\ref{prop:LS-charge}), Propositions~\ref{prop:insertion} and~\ref{prop:equal-classes} are equivalent to classical facts about the major index, see e.g.\ the work by Barcelo, Maule, and Sundaram~\cite{BMS02}.

\begin{theorem}\label{thm:dag}
The relation $\sigma \to \tau$ with $\sigma\not= \tau$ defines a directed acyclic graph \textup{(DAG)} on $\Sn$, along which the total charge is nondecreasing. Moreover, the relation $\sigma \two \tau$ with $\sigma\not= \tau$ defines a \textup{DAG} on each residue class $\Sn^{(\kappa)}$, and the $n$ \textup{DAGs} $(\Sn^{(\kappa)},\two)$, $\kappa=0,1,\dots,n-1$, are pairwise isomorphic, each having $(n-1)!$ vertices.
\end{theorem}
\begin{proof}
Acyclicity follows immediately from Theorem~\ref{thm:acyclicity}, which states that any cycle $\sigma_1 \to \sigma_2 \to \cdots \to \sigma_\ell \to \sigma_1$ implies $\sigma_1 = \cdots = \sigma_\ell$, and since $\two$ is contained in $\to$, the same holds for $\two$. The monotonicity of the total charge is Lemma~\ref{lem:shift}. By Corollary~\ref{cor:charge-mod-n}, the relation $\two$ does not connect different residue classes, and the isomorphisms are given by Corollary~\ref{cor:residue-isom-strong}. Finally, Proposition~\ref{prop:equal-classes} gives $\abs{\Sn^{(\kappa)}} = (n-1)!$.
\end{proof}

%%%%%%%%%%%%%%%%%%%%%%%%%%%%%%%%%%%%%%%%%%%%
\section{A ranked poset structure}
\label{sec:rankedPoset}

In this section, we define a partial order $\preceq$ on $\Sn$ that gives each residue class $\Sn^{(\kappa)}$, $0\le \kappa\le n-1$, a ranked poset structure.

For $\sigma\in\Sn$ and $1\le i\le n-1$, we call $i$ a \emph{big descent} of $\sigma$ if $\sigma(i)>\sigma(i+1)+1$, and a \emph{big ascent} if $\sigma(i+1)>\sigma(i)+1$. We also say that $\sigma$ has a \emph{big cyclic descent} if $\sigma(n)>\sigma(1)+1$, and a \emph{big cyclic ascent} if $\sigma(1)>\sigma(n)+1$. Let $s_i$ be the simple transposition, so that $\sigma\circ s_i$ swaps the entries of $\sigma$ in positions $i$ and $i+1$, and let $s_0$ swap the entries in positions $1$ and $n$. Recall the notation $\delta_n = n\,(n-1)\cdots 1$ for the decreasing permutation of size $n$.

\begin{figure}[ht]
\begin{tikzpicture}[
   every node/.style={draw=lightgray,fill=cream,rounded corners=2pt,inner sep=2.5pt,font=\small},
   thick,draw=edgeblue, scale=1.15]
  \node (n3412) at (0,4) 	{3412};
  \node (n3142) at (0,3) 	{3142};
  \node (n1342) at (-1,2)	{1342};
  \node (n3124) at (1,2) 	{3124};
  \node (n1324) at (0,1) 	{1324};
  \node (n4321) at (0,0)	{4321};
  \draw (n3412)--(n3142) node[draw=none,fill=none,midway,left]{$s_2$};
  \draw (n3142)--(n1342) node[draw=none,fill=none,midway,left]{$s_1$};
  \draw (n3142)--(n3124) node[draw=none,fill=none,midway,right]{$s_3$};
  \draw (n1342)--(n1324) node[draw=none,fill=none,midway,left]{$s_3$};
  \draw (n3124)--(n1324) node[draw=none,fill=none,midway,right]{$s_1$};
  \draw (n1324)--(n4321) node[draw=none,fill=none,midway,right]{$s_0$};
  \foreach \r in {0,...,4}{\node[draw=none,fill=none,color=gray] at (-2.3,4-\r) {rk $\r$};}
  \draw[thick, dashed, draw=edgecoral,->] (n4321) to[bend left=25] (n3142);
  \draw[thick, dashed, draw=edgecoral,->] (n1324) to[bend right=25] (n3412);
\end{tikzpicture}
\caption{Poset structure on $(S_4^{(0)},\preceq)$. Dashed arrows indicate the relation $\to$.}
\label{fig:poset_n4}
\end{figure}
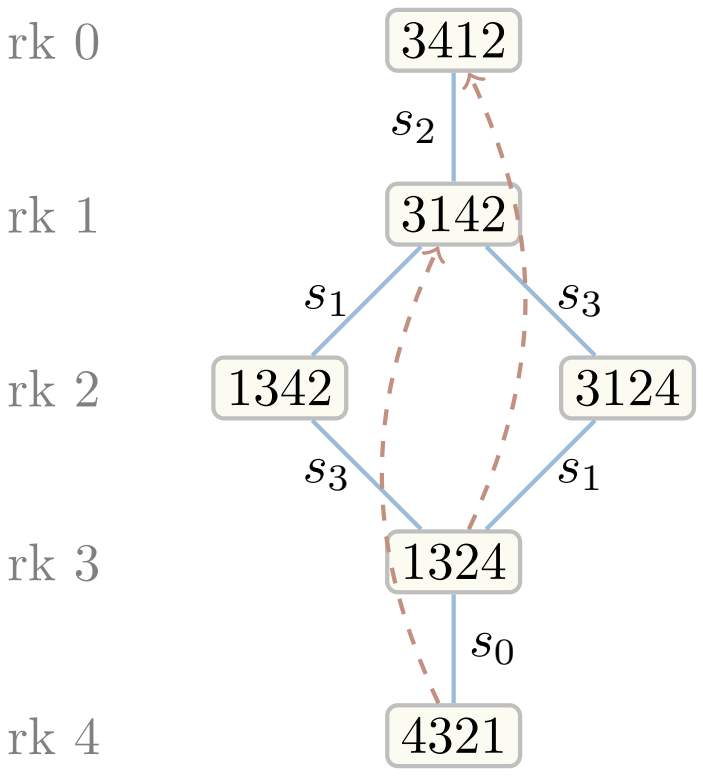

Let $\preceq$ be the relation on $\Sn$ generated by the covering relations
\[ \sigma\gtrdot \sigma\circ s_i \quad\text{if $i$ is a big descent}, \]
together with the {\em affine cover} 
\[ \sigma\gtrdot \sigma\circ s_0 \quad\text{if $\sigma$ has a big cyclic descent}. \]
We will see in Lemma~\ref{lem:rank-step} that these covering relations generate a partial order. Note that $\sigma$ is covered by some element if and only if $\sigma$ has a big ascent or a big cyclic ascent. We will show that $(\Sn,\preceq)$ is \emph{ranked} with connected components $\Sn^{(\kappa)}$, $0\le \kappa\le n-1$, each with a unique maximum of rank 0 and a unique minimum of rank $\binom{n}{3}$. An example is shown in Figure~\ref{fig:poset_n4}.

\begin{proposition}\label{prop:charge-swap}
Let $\sigma\in\Sn$ and $i\in\{1,\dots,n-1\}$.
\begin{enumerate}[label=\textup{(\roman*)},itemsep=3pt]
\item $\ch(\sigma\circ s_i)=\ch(\sigma)$ if $|\sigma(i)-\sigma(i+1)|\ge 2$, and $\ch(\sigma\circ s_i)\not\equiv\ch(\sigma)\!\pmod n$ otherwise;
\item $\ch(\sigma\circ s_0)\equiv\ch(\sigma)\!\pmod n$ if and only if $|\sigma(n)-\sigma(1)|\ge 2$.
\end{enumerate}
\end{proposition}
\begin{proof}
(i) Let $a=\sigma(i)$ and $b=\sigma(i+1)$. By Lemma~\ref{lem:total_charge}, $\ch(\sigma)=\sum_{k=1}^{n}(n-k+1)\,\epsilon_k$, where $\epsilon_k$ only depends on the relative order of $k-1$ and $k$ in $\sigma$. The swap $\sigma\circ s_i$ only changes the relative order of $a$ and $b$; for every $k\ne a,b$, the position of $k$ relative to both $a$ and $b$ is unchanged. Hence $\epsilon_k$ can only change if $\{k-1,k\}=\{a,b\}$.

If $|a-b|\ge 2$, no such $k$ exists, so every $\epsilon_k$ is unchanged and $\ch(\sigma\circ s_i)=\ch(\sigma)$. If $|a-b|=1$, then $\{a,b\}=\{m-1,m\}$ with $m=\max(a,b)\ge 2$, and only $\epsilon_m$ changes. Hence the total charge changes by $\pm(n-m+1)$, which is a nonzero residue mod $n$ since $1\le n-m+1\le n-1$.

(ii) Since $\sigma\circ\varrho = \sigma(2)\cdots\sigma(n)\,\sigma(1)$, swapping its last two entries gives
\[ (\sigma\circ\varrho)\circ s_{n-1} = (\sigma\circ s_0)\circ\varrho. \]
By Lemma~\ref{lem:cyclage-shift}, $\ch(\sigma\circ\varrho)\equiv\ch(\sigma)+1$ and $\ch\big((\sigma\circ s_0)\circ\varrho\big)\equiv\ch(\sigma\circ s_0)+1 \!\pmod n$. Therefore, $\ch(\sigma\circ s_0)\equiv\ch(\sigma)\pmod n$ if and only if $\ch\big((\sigma\circ\varrho)\circ s_{n-1}\big)\equiv\ch(\sigma\circ\varrho)\pmod n$, and by part (i) applied to $\sigma\circ\varrho$ at position $n-1$, this happens if and only if $|\sigma(n)-\sigma(1)|\ge 2$.
\end{proof}

\begin{corollary}\label{cor:components}
Every connected component of $(\Sn,\preceq)$ is contained in one of the total charge residue classes $\Sn^{(\kappa)}$, $\kappa\in\{0,1,\dots,n-1\}$.
\end{corollary}

Note that the cyclage $\sigma\mapsto\sigma\circ\varrho$ sends the big descents of $\sigma$ at positions $2,\dots,n-1$ to big descents of $\sigma\circ\varrho$ at positions $1,\dots,n-2$, the big cyclic descent of $\sigma$ to a big descent of $\sigma\circ\varrho$ at position $n-1$, and a big descent of $\sigma$ at position $1$ to a big cyclic descent of $\sigma\circ\varrho$. Hence the covering relations only depend on the cyclic order of the entries, and $\sigma\mapsto\sigma\circ\varrho$ is an automorphism of $(\Sn,\preceq)$ that maps $\Sn^{(\kappa)}$ onto $\Sn^{(\kappa+1)}$ by Lemma~\ref{lem:cyclage-shift}.

We now introduce a statistic that will turn out to be the rank function of $(\Sn^{(\kappa)},\preceq)$. We read one-line notations cyclically. Deleting the entry $1$ from $\sigma$ and reading the remaining entries cyclically, starting with the entry immediately to the right of $1$, yields a word $\sigma^{(1)}$ on $\{2,\dots,n\}$. Deleting the entry $2$ from $\sigma^{(1)}$ and reading the remaining entries cyclically, now starting with the entry immediately to the right of $2$, yields a word $\sigma^{(2)}$ on $\{3,\dots,n\}$, and so on. In general, $\sigma^{(k)}$ is the word on $\{k+1,\dots,n\}$ obtained by peeling off $1,2,\dots,k$ in this way, each deletion starting the reading just after the entry removed. For instance, if $\pos_\sigma(1)=3$, then 
\[ \sigma^{(1)} = \sigma(4)\,\sigma(5)\cdots\sigma(n)\,\sigma(1)\,\sigma(2). \]
For a word $u$ with distinct entries, we let $\red(u)$ denote its reduction, i.e., the permutation obtained by replacing the $j$th smallest entry of $u$ by $j$, and we let $\coch(u)=\coch(\red(u))$.
For $\sigma\in\Sn$, we let
\[ R(\sigma) = \sum_{k=1}^{n-2} \coch\big(\sigma^{(k)}\big). \]

Note that if $\sigma=\id_n$, then every $\sigma^{(k)}$ is an increasing word and has therefore total cocharge $0$, so $R(\id_n)=0$. For the component $S_4^{(0)}$ of Figure~\ref{fig:poset_n4}, we have $R(\sigma) = \coch(\sigma^{(1)})+\coch(\sigma^{(2)})$. For instance, if $\sigma=1324$, then the entry $1$ sits in position $1$, so $\sigma^{(1)}=324$, whose cocharge vector is $(1,0,1)$ and whose total cocharge is $2$. The entry $2$ then sits in position $2$ of $\sigma^{(1)}$, so $\sigma^{(2)}=43$, of total cocharge $1$. Hence $R(1324)=2+1=3$. The computation of $R$ for the whole component is shown in Table~\ref{tab:rank_n4}, where the number in brackets indicates the total cocharge of the subword.

\begin{table}[ht!]
\begin{tabular}{cccc}
$\sigma$ & $\sigma^{(1)}$ & $\sigma^{(2)}$ & $R(\sigma)$ \\[2pt] \hline
\rule{0ex}{3ex}%
$3412$ & $234\ [0]$ & $34\ [0]$ & $0$ \\[1pt]
$3142$ & $423\ [1]$ & $34\ [0]$ & $1$ \\[1pt]
$1342$ & $342\ [2]$ & $34\ [0]$ & $2$ \\[1pt]
$3124$ & $243\ [1]$ & $43\ [1]$ & $2$ \\[1pt]
$1324$ & $324\ [2]$ & $43\ [1]$ & $3$ \\[1pt]
$4321$ & $432\ [3]$ & $43\ [1]$ & $4$\\[3pt]
\end{tabular}
\caption{The statistic $R$ on $S_4^{(0)}$.}
\label{tab:rank_n4}
\end{table}

By Lemma~\ref{lem:sum-ch-coch}, $\coch(\sigma)=\binom{n}{2}-\ch(\sigma)$, so Proposition~\ref{prop:charge-swap}(i) and the proof of Lemma~\ref{lem:cyclage-shift} give the following cocharge analogues: for $1\le i\le n-1$,
\begin{gather}
\label{eq:coch-swap}
 \coch(\sigma\circ s_i)=\coch(\sigma) \quad\text{if } |\sigma(i)-\sigma(i+1)|\ge 2, \text{ and} \\[2pt]
\label{eq:coch-rot}
 \coch(\sigma\circ\varrho) = \begin{cases} \coch(\sigma)-1 &\text{if } \sigma(1)>1,\\ \coch(\sigma)+n-1 &\text{if } \sigma(1)=1. \end{cases}
\end{gather}
In particular, moving the last entry of $\sigma$ to the front increases the total cocharge by exactly one, provided that entry is larger than $1$ (not the smallest entry). Since reduction commutes with these operations, both statements apply verbatim to words with distinct entries.

\begin{lemma}\label{lem:rank-step}
If $\sigma\gtrdot\sigma\circ s_i$ is a covering relation, then $R(\sigma\circ s_i)=R(\sigma)+1$. In particular, $R$ strictly increases along covering relations, so the relation $\preceq$ is a partial order.
\end{lemma}
\begin{proof}
Let $\sigma^{(0)}=\sigma$. By construction, $\sigma^{(k+1)}$ is obtained from $\sigma^{(k)}$ by deleting its smallest entry $k+1$ and starting the reading just after it. Consequently, $\sigma^{(k+1)}$ depends only on the \emph{cyclic} word of $\sigma^{(k)}$, and so does $\sigma^{(j)}$ for every $j>k$.

Suppose $\sigma\gtrdot\sigma\circ s_i$ for some $0\le i\le n-1$, and let $a$ and $b$ (with $a-b>1$) be the two swapped entries, so that $a$ is immediately to the left of $b$ in $\sigma$, cyclically. The words $\sigma^{(k)}$ and $(\sigma\circ s_i)^{(k)}$ are related as follows:
\begin{itemize}[itemsep=3pt,leftmargin=14pt]
\item If $k<b$, then $a$ and $b$ remain consecutive in $\sigma^{(k)}$, with $a$ immediately before $b$, and the reading of $\sigma^{(k)}$ starts just after a deleted entry, hence not between $a$ and $b$. Thus $(\sigma\circ s_i)^{(k)}$ is obtained from $\sigma^{(k)}$ by an interior swap of two consecutive entries. After reduction these entries still differ by at least $2$, since $a-1\ge b+1>k$ has not been deleted. By \eqref{eq:coch-swap}, $\coch\big((\sigma\circ s_i)^{(k)}\big)=\coch\big(\sigma^{(k)}\big)$.
\item If $k=b$, the reading of $\sigma^{(b)}$ starts just after $b$, so $a$ is the last entry of $\sigma^{(b)}$ because it immediately precedes $b$ in $\sigma^{(b-1)}$. In $(\sigma\circ s_i)^{(b-1)}$ the entry $a$ immediately follows $b$, so it is the first entry of $(\sigma\circ s_i)^{(b)}$. The remaining entries appear in the same order in both words. Hence $(\sigma\circ s_i)^{(b)}$ is obtained from $\sigma^{(b)}$ by moving its last entry $a$ to the front, and $a$ is not the smallest entry of the word since $b+1<a$ is still present. By \eqref{eq:coch-rot}, $\coch\big((\sigma\circ s_i)^{(b)}\big)=\coch\big(\sigma^{(b)}\big)+1$.
\item If $k>b$, then $\sigma^{(b)}$ and $(\sigma\circ s_i)^{(b)}$ have the same cyclic word, so $(\sigma\circ s_i)^{(k)}=\sigma^{(k)}$.
\end{itemize}
Resolving the big descent therefore raises only the total cocharge of $\sigma^{(b)}$ by one and leaves all the others unchanged, thus $R(\sigma\circ s_i)=R(\sigma)+1$.

Finally, since $R$ strictly increases along covering relations, there is no cycle of covering relations, so the transitive closure of the covering relations is antisymmetric. Hence $\preceq$ is a partial order.
\end{proof}

For every $\kappa$, there are unique $\kappa_0,\kappa_1\in \{0,\dots,n-1\}$ such that 
\[ \ch(\id_n\circ\varrho^{\kappa_0})\equiv \ch(\delta_n\circ\varrho^{\kappa_1})\equiv \kappa\!\pmod{n}. \] 

\begin{proposition}\label{prop:max-min}
For every $\kappa\in\{0,1,\dots,n-1\}$, the residue class $\Sn^{(\kappa)}$ is a connected component of $(\Sn,\preceq)$, with unique maximum $\id_n\circ\varrho^{\kappa_0}$ and unique minimum $\delta_n\circ\varrho^{\kappa_1}$.
\end{proposition}
\begin{proof}
Suppose $\sigma\in \Sn^{(\kappa)}$ is a maximal element, that is, $\sigma$ has neither a big ascent nor a big cyclic ascent. Having no big ascent means that $\sigma = \id_{\ell_1} \ominus \cdots \ominus \id_{\ell_k}$ for some $k\ge 1$ and $\ell_1+\cdots+\ell_k=n$. Now, $\sigma(1)=n-\ell_1+1$ and $\sigma(n)=\ell_k$, so having no big cyclic ascent implies $\ell_1+\ell_k\ge n$, forcing $k\le 2$. Hence $\sigma = \id_{n-\ell}\ominus \id_{\ell} = \id_n\circ\varrho^{\ell}$ for some $0\le \ell<n$, and since $\ch(\sigma)\equiv\kappa\!\pmod n$, we must have $\ell=\kappa_0$ by Lemma~\ref{lem:cyclage-shift}. Thus $\id_n\circ\varrho^{\kappa_0}$ is the only maximal element of $\Sn^{(\kappa)}$. 

Since $(\Sn,\preceq)$ is a finite poset by Lemma~\ref{lem:rank-step}, every $\sigma\in\Sn^{(\kappa)}$ lies below some maximal element, which by Corollary~\ref{cor:components} belongs to $\Sn^{(\kappa)}$ and is therefore $\id_n\circ\varrho^{\kappa_0}$. This shows that $\Sn^{(\kappa)}$ is connected. The same argument with ascents replaced by descents (and $\ominus$ by $\oplus$) shows that $\delta_n\circ\varrho^{\kappa_1}$ is the unique minimum.
\end{proof}

By Proposition~\ref{prop:max-min}, every $\sigma\in\Sn^{(\kappa)}$ is the bottom of a chain of covering relations starting at the maximum $\id_n\circ\varrho^{\kappa_0}$. We define $\rk(\sigma)$ to be the length of such a chain.

\begin{proposition}\label{prop:rank}
Each $(\Sn^{(\kappa)},\preceq)$ is a ranked poset with rank function
\[ \rk(\sigma) = R(\sigma) = \sum_{k=1}^{n-2} \coch\big(\sigma^{(k)}\big). \]
In particular, $\rk(\id_n\circ\varrho^{\kappa_0})=0$ and $\rk(\delta_n\circ\varrho^{\kappa_1})=\binom{n}{3}$.
\end{proposition}
\begin{proof}
For every $\ell$, each $(\id_n\circ\varrho^{\ell})^{(k)}=(k+1)\,(k+2)\cdots n$ is increasing, so $R(\id_n\circ\varrho^{\ell})=0$. By Lemma~\ref{lem:rank-step}, any chain of covering relations from $\id_n\circ\varrho^{\kappa_0}$ down to $\sigma$ has exactly $R(\sigma)$ steps. Since this holds for every such chain, $(\Sn^{(\kappa)},\preceq)$ is ranked and $\rk(\sigma) = R(\sigma)$. Finally, since each $\delta_n^{(k)}$ is the decreasing word on $n-k$ letters, we have $\rk(\delta_n\circ\varrho^{\kappa_1}) = \sum_{k=1}^{n-2} \binom{n-k}{2} = \binom{n}{3}$.
\end{proof}

\begin{remark}
Reading the one-line notation cyclically identifies each $\Sn^{(\kappa)}$ with the set of circular permutations of \cite{ACR21}, since every cyclic word has exactly one rotation in each residue class (Lemma~\ref{lem:cyclage-shift}). Under this identification, our big descents are their large circular descents, and their order relation replaces a circular factor $sr$ with $s>r+1$ by $rs$, moving up, while ours moves down. Hence $(\Sn^{(\kappa)},\preceq)$ is the poset of \cite{ACR21} with the order reversed. Both rank functions vanish at the rotations of $\id_n$ and change by one along covering relations, so $\rk$ coincides with the statistic $N$ defined in \cite{ACR21}, and Proposition~\ref{prop:rank} gives a new formula for it. In particular, by the results of \cite{ACR21}, each $(\Sn^{(\kappa)},\preceq)$ is a lattice, isomorphic to an interval of the affine symmetric group under the left weak order.
\end{remark}

%%%%%%%%%%%%%%%%%%%%%%%%%%%%%%%%%%%%%%%%%%%%
\subsection{A strong Bruhat-type refinement}
\label{subsec:bruhat}

The covering relations of $\preceq$ swap two cyclically adjacent entries. We now allow swaps of entries that are farther apart, in the spirit of the Bruhat order, and show that the resulting refinement of $\preceq$ has the same rank function.

We identify $\sigma$ with its graph $\Gamma(\sigma)=\{(i,\sigma(i)) : 1\le i\le n\}$ and read positions cyclically. 

For positions $p\ne q$, let $(p,q)$ denote the set of positions met strictly between $p$ and $q$ when the positions are read cyclically to the right starting at $p$. For two entries $c>d$ of $\sigma$, let
\[ A_\sigma(c,d) = \big(\pos_\sigma(c),\pos_\sigma(d)\big)\times\{d-1,d,\dots,c,c+1\}. \]
We say that $(c,d)$ is a \emph{big cyclic Bruhat descent} of $\sigma$ if $c-d\ge 2$ and $\Gamma(\sigma)\cap A_\sigma(c,d)=\varnothing$. In other words, every entry met strictly between $c$ and $d$, when $\sigma$ is read cyclically to the right starting at $c$, is either smaller than $d-1$ or larger than $c+1$. Note that a big descent at position $i$ is a big cyclic Bruhat descent with $(c,d)=(\sigma(i),\sigma(i+1))$ and $(\pos_\sigma(c),\pos_\sigma(d))=\varnothing$, and a big cyclic descent is one with $(c,d)=(\sigma(n),\sigma(1))$. For comparison, the covering relations of the Bruhat order on $\Sn$ correspond to pairs $c>d$ with $\pos_\sigma(c)<\pos_\sigma(d)$ such that $\Gamma(\sigma)$ does not meet the rectangle $(\pos_\sigma(c),\pos_\sigma(d))\times\{d+1,\dots,c-1\}$.

Let $\preceq_S$ be the relation on $\Sn$ generated by the covering relations
\[ \sigma\gtrdot_S \sigma\circ t_{ij} \;\text{ if $(\sigma(i),\sigma(j))$ is a big cyclic Bruhat descent of $\sigma$}, \]
where $t_{ij}=(i\,j)$ denotes the transposition of positions $i$ and $j$. Since the covering relations of $\preceq$ are among those of $\preceq_S$, every relation $\sigma\preceq\tau$ implies $\sigma\preceq_S\tau$. We also write $\tau\lessdot\sigma$ for $\sigma\gtrdot\tau$, and similarly $\tau\lessdot_S\sigma$ for $\sigma\gtrdot_S\tau$.

\begin{lemma}\label{lem:bruhat-step}
If $\sigma\gtrdot_S\tau$ is a covering relation, then $\rk(\tau)=\rk(\sigma)+1$ and $\ch(\tau)\equiv\ch(\sigma)\!\pmod n$.
\end{lemma}
\begin{proof}
Let $(c,d)$ be the big cyclic Bruhat descent that is resolved. Since $\sigma\mapsto\sigma\circ\varrho$ is an automorphism of $(\Sn,\preceq)$ that preserves big cyclic Bruhat descents, the rank, and $\ch$ modulo $n$, we may assume that $c=\sigma(i)$ and $d=\sigma(j)$ with $i<j$, so that $\tau=\sigma\circ t_{ij}$ and the entries $x_1,\dots,x_m$ of $\sigma$ in positions $i+1,\dots,j-1$ satisfy $x_\ell<d-1$ or $x_\ell>c+1$ for every $\ell$. Write
\[ t_{ij} = (i\,j) = s_i\, s_{i+1}\cdots s_{j-2}\; s_{j-1}\; s_{j-2}\cdots s_{i+1}\, s_i. \]
Applying these transpositions from left to right, the first $j-i-1$ swaps move $c$ to the right past $x_1,\dots,x_m$, the next swap exchanges $c$ and $d$, and the last $j-i-1$ swaps move $d$ to the left past $x_m,\dots,x_1$. Every swap exchanges two adjacent entries that differ by at least $2$: this holds for $c$ and $d$ since $c-d\ge 2$, and for $c$ or $d$ and $x_\ell$ since $x_\ell\notin\{d-1,\dots,c+1\}$. Hence, by Proposition~\ref{prop:charge-swap}(i), the total charge is preserved at every step, and $\ch(\tau)=\ch(\sigma)$. Since a rotation shifts the total charge of both permutations by the same amount modulo $n$, this gives $\ch(\tau)\equiv\ch(\sigma)\!\pmod n$ for the original pair.

Moreover, each swap resolves either a big descent or a big ascent, so by Lemma~\ref{lem:rank-step} it changes the rank by $+1$ or $-1$, respectively. When $c$ moves past $x_\ell$, this is a big descent if $x_\ell<d-1$ and a big ascent if $x_\ell>c+1$; when $d$ moves past $x_\ell$, it is a big descent if $x_\ell>c+1$ and a big ascent if $x_\ell<d-1$. Thus, for every $\ell$, the two swaps involving $x_\ell$ contribute $+1-1=0$ to the total change of $\rk$, and the swap of $c$ and $d$ contributes $+1$. Therefore, $\rk(\tau)=\rk(\sigma)+1$.
\end{proof}

\begin{proposition}\label{prop:bruhat}
The relation $\preceq_S$ is a partial order on $\Sn$ whose connected components are the residue classes $\Sn^{(\kappa)}$, and each $(\Sn^{(\kappa)},\preceq_S)$ is a ranked poset with the same rank function, the same maximum, and the same minimum as $(\Sn^{(\kappa)},\preceq)$.
\end{proposition}
\begin{proof}
By Lemma~\ref{lem:bruhat-step}, $\rk$ strictly increases along the covering relations of $\preceq_S$, so $\preceq_S$ is a partial order, and these covering relations stay within the residue classes. Since $\preceq_S$ refines $\preceq$ and each $\Sn^{(\kappa)}$ is connected under $\preceq$, the connected components of $\preceq_S$ are the classes $\Sn^{(\kappa)}$. Moreover, a maximal (resp.\ minimal) element of $(\Sn^{(\kappa)},\preceq_S)$ is also maximal (resp.\ minimal) for $\preceq$, so by Proposition~\ref{prop:max-min}, $\id_n\circ\varrho^{\kappa_0}$ and $\delta_n\circ\varrho^{\kappa_1}$ are still the unique maximum and minimum of $\Sn^{(\kappa)}$. Since every covering relation of $\preceq_S$ raises $\rk$ by exactly one, $(\Sn^{(\kappa)},\preceq_S)$ is ranked with rank function $\rk$.
\end{proof}

\begin{figure}[ht]
\begin{tikzpicture}[
   every node/.style={draw=lightgray,fill=cream,rounded corners=2pt,inner sep=2.5pt,font=\small},
   thick,draw=edgeblue, scale=1]
  \node (n12345) at (0.00,12.5) {12345};
  \node (n52341) at (0.00,11.25) {52341};
  \node (n25341) at (-1.15,10.0) {25341};
  \node (n52314) at (1.15,10.0) {52314};
  \node (n23541) at (-2.30,8.75) {23541};
  \node (n25314) at (0.00,8.75) {25314};
  \node (n52134) at (2.30,8.75) {52134};
  \node (n23514) at (-2.30,7.5) {23514};
  \node (n45312) at (0.00,7.5) {45312};
  \node (n25134) at (2.30,7.5) {25134};
  \node (n43512) at (-3.45,6.25) {43512};
  \node (n23154) at (-1.15,6.25) {23154};
  \node (n21534) at (1.15,6.25) {21534};
  \node (n45132) at (3.45,6.25) {45132};
  \node (n43152) at (-2.30,5.0) {43152};
  \node (n21354) at (0.00,5.0) {21354};
  \node (n41532) at (2.30,5.0) {41532};
  \node (n43125) at (-2.30,3.75) {43125};
  \node (n41352) at (0.00,3.75) {41352};
  \node (n14532) at (2.30,3.75) {14532};
  \node (n41325) at (-1.15,2.5) {41325};
  \node (n14352) at (1.15,2.5) {14352};
  \node (n14325) at (0.00,1.25) {14325};
  \node (n54321) at (0.00,0.0) {54321};
  \draw (n12345)--(n52341) node[draw=none,fill=none,midway,right,font=\scriptsize]{$s_0$};
  \draw (n14325)--(n54321) node[draw=none,fill=none,midway,right,font=\scriptsize]{$s_0$};
  \draw (n14352)--(n14325) node[draw=none,fill=none,midway,right,font=\scriptsize]{$s_4$};
  \draw (n14532)--(n14352) node[draw=none,fill=none,midway,right,font=\scriptsize]{$s_3$};
  \draw (n21354)--(n41352) node[draw=none,fill=none,midway,right,font=\scriptsize]{$s_0$};
  \draw (n21534)--(n21354) node[draw=none,fill=none,midway,left,font=\scriptsize]{$s_3$};
  \draw (n21534)--(n41532) node[draw=none,fill=none,midway,right,font=\scriptsize]{$s_0$};
  \draw (n23154)--(n21354) node[draw=none,fill=none,midway,right,font=\scriptsize]{$s_2$};
  \draw (n23154)--(n43152) node[draw=none,fill=none,midway,left,font=\scriptsize]{$s_0$};
  \draw (n23514)--(n23154) node[draw=none,fill=none,pos=0.6,right,font=\scriptsize]{$s_3$};
  \draw (n23514)--(n43512) node[draw=none,fill=none,pos=0.6,left,font=\scriptsize]{$s_0$};
  \draw (n23541)--(n23514) node[draw=none,fill=none,midway,left,font=\scriptsize]{$s_4$};
  \draw (n25134)--(n21534) node[draw=none,fill=none,pos=0.6,left,font=\scriptsize]{$s_2$};
  \draw (n25134)--(n45132) node[draw=none,fill=none,pos=0.6,right,font=\scriptsize]{$s_0$};
  \draw (n25314)--(n23514) node[draw=none,fill=none,midway,left=2pt,font=\scriptsize]{$s_2$};
  \draw (n25314)--(n25134) node[draw=none,fill=none,midway,right=2pt,font=\scriptsize]{$s_3$};
  \draw (n25314)--(n45312) node[draw=none,fill=none,midway,right,font=\scriptsize]{$s_0$};
  \draw (n25341)--(n23541) node[draw=none,fill=none,midway,left,font=\scriptsize]{$s_2$};
  \draw (n25341)--(n25314) node[draw=none,fill=none,midway,right,font=\scriptsize]{$s_4$};
  \draw (n41325)--(n14325) node[draw=none,fill=none,midway,left,font=\scriptsize]{$s_1$};
  \draw (n41352)--(n14352) node[draw=none,fill=none,midway,right,font=\scriptsize]{$s_1$};
  \draw (n41352)--(n41325) node[draw=none,fill=none,midway,left,font=\scriptsize]{$s_4$};
  \draw (n41532)--(n14532) node[draw=none,fill=none,midway,right,font=\scriptsize]{$s_1$};
  \draw (n41532)--(n41352) node[draw=none,fill=none,midway,left=2pt,font=\scriptsize]{$s_3$};
  \draw (n43125)--(n41325) node[draw=none,fill=none,midway,left,font=\scriptsize]{$s_2$};
  \draw (n43152)--(n41352) node[draw=none,fill=none,midway,right=2pt,font=\scriptsize]{$s_2$};
  \draw (n43152)--(n43125) node[draw=none,fill=none,midway,left,font=\scriptsize]{$s_4$};
  \draw (n43512)--(n43152) node[draw=none,fill=none,midway,left,font=\scriptsize]{$s_3$};
  \draw (n45132)--(n41532) node[draw=none,fill=none,midway,right,font=\scriptsize]{$s_2$};
  \draw (n45312)--(n43512) node[draw=none,fill=none,pos=0.6,left=3pt,font=\scriptsize]{$s_2$};
  \draw (n45312)--(n45132) node[draw=none,fill=none,pos=0.6,right=2pt,font=\scriptsize]{$s_3$};
  \draw (n52134)--(n25134) node[draw=none,fill=none,midway,right,font=\scriptsize]{$s_1$};
  \draw (n52314)--(n25314) node[draw=none,fill=none,midway,left,font=\scriptsize]{$s_1$};
  \draw (n52314)--(n52134) node[draw=none,fill=none,midway,right,font=\scriptsize]{$s_3$};
  \draw (n52341)--(n25341) node[draw=none,fill=none,midway,left,font=\scriptsize]{$s_1$};
  \draw (n52341)--(n52314) node[draw=none,fill=none,midway,right,font=\scriptsize]{$s_4$};
  \foreach \r in {0,...,10}{\node[draw=none,fill=none,color=gray] at (-5.0,{(10-\r)*1.25}) {rk $\r$};}
  \draw[thin,draw=edgecoral] (n23514) to[bend right=14] node[draw=none,fill=none,midway,sloped,above,font=\tiny,color=labelcoral]{$(2\,4)$} (n21534);
  \draw[thin,draw=edgecoral] (n25134) to[bend left=14] node[draw=none,fill=none,midway,sloped,above,font=\tiny,color=labelcoral]{$(2\,4)$} (n23154);
  \draw[thin,draw=edgecoral] (n43512) to[bend right=24] node[draw=none,fill=none,pos=0.4,sloped,above,font=\tiny,color=labelcoral]{$(2\,4)$} (n41532);
  \draw[thin,draw=edgecoral] (n45132) to[bend left=24] node[draw=none,fill=none,pos=0.4,sloped,above,font=\tiny,color=labelcoral]{$(2\,4)$} (n43152);
\end{tikzpicture}
\caption{Poset structure on $(S_5^{(0)},\preceq)$. The thin curved edges are the additional covering relations of $\preceq_S$, labeled by the transposition of positions.}
\label{fig:poset_n5}
\end{figure}
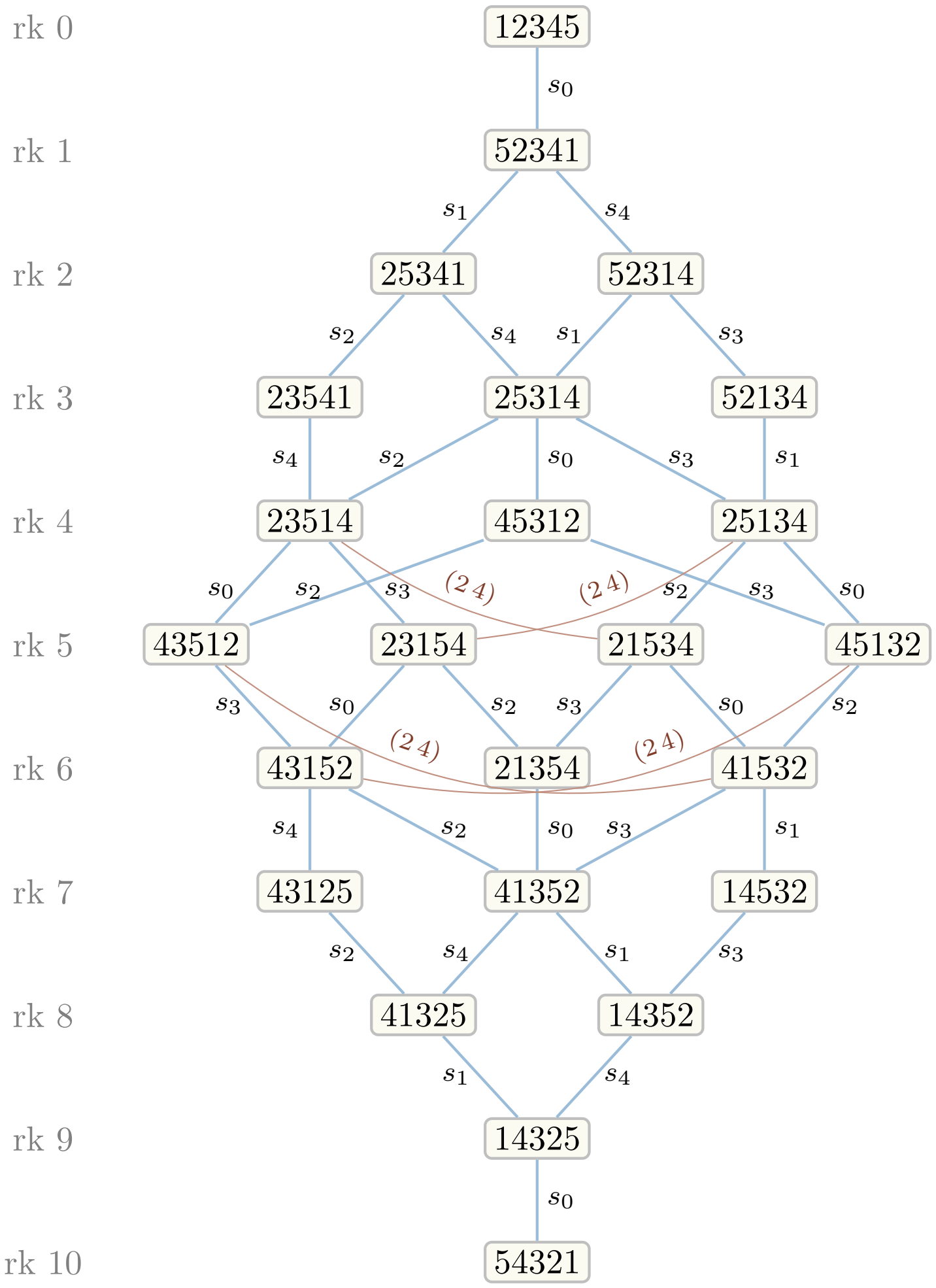

For $n=5$, the poset $(\Sn^{(\kappa)},\preceq)$ has $36$ covering relations, while $(\Sn^{(\kappa)},\preceq_S)$ has $40$ (see Figure~\ref{fig:poset_n5}). The refinement seems to be what is needed to compare the stronger charge-cocharge relation with the poset structure.

\begin{proposition}\label{prop:strong-vs-bruhat}
If $\sigma\two\tau$, then $\sigma\preceq_S\tau$. In particular, if $\sigma\not=\tau$, then $\rk(\sigma) > \rk(\tau)$.
\end{proposition}

The proof of this proposition is given in Appendix~\ref{app:proof} (see Theorem~\ref{thm:bruhat-beads}). We have placed it there for two reasons: it was generated by AI (Claude Fable 5.1), and it relies on concepts (abaci and $n$-cores) that, although simple, lie somewhat outside the scope of this paper. The proof has been thoroughly checked by the authors.

%%%%%%%%%%%%%%%%%%%%%%%%%%%%%%%%%%%%%%%%%%%%
%%%%%%%%%%%%%%%%%%%%%%%%%%%%%%%%%%%%%%%%%%%%
\appendix
\section{Proof of Proposition~\ref{prop:strong-vs-bruhat}}
\label{app:proof}

Throughout, $\sigma,\tau$ lie in a fixed residue class $\Sn^{(\kappa)}$, and we normalize cocharge vectors so that they have the same sum. More precisely, we let $x(\sigma)=\cochv(\sigma)-c_\sigma\mathbf{1}$, with $c_\sigma\in\mathbb{Z}$ chosen so that $\sum_p x(\sigma)_p$ is the same for all $\sigma$ in the class (possible by Lemma~\ref{lem:sum-ch-coch}).

%%%%%%%%%%%%%%%%%%%%%%%%%%%%%%%%%%%%%%%%%%%%
\subsection{The bead picture}
\label{subsec:beads}

Draw the vector $x=x(\sigma)$ as an abacus, in which runner $p$ carries beads at the integers $p+n\ell$, $\ell\le x_p$, so that its top bead is at $q_p=q_p(\sigma):=p+n\,x_p$. Let $Q(\sigma)=\{q_1,\dots,q_n\}$ and, for $j\in\mathbb{Z}$,
\[ F_\sigma(j)=\#\{(p,\ell):\ \ell\le x_p,\ p+n\ell>j\}, \]
the number of beads above $j$. For $\sigma,\tau\in\Sn^{(\kappa)}$ we write $\sigma\sqsubseteq\tau$ if $F_\tau(j)\le F_\sigma(j)$ for all $j$. This is a partial order, since $F_\sigma$ determines the set of beads, which in turn determines $Q(\sigma)$, and thus $\cochv(\sigma)$ and $\sigma$ as well (Proposition~\ref{prop:valid-charge} and \eqref{eq:reverse}).

\begin{remark}
The beads are the $1$-bits of the edge sequence of an $n$-core, as in \cite[\S8.3]{LLMS10}. In each residue class, the bits read $\cdots111000\cdots$, and the core is determined by the switching points. In the notation of \cite{LLMS10}, the extended offset sequence $(d_i)_{i\in\mathbb{Z}}$ is defined by $p_{i-1+n(d_i-1)}=1$ and $p_{i-1+nd_i}=0$, so that
\[ x_p(\sigma)=d_{p+1}\big(\mathrm{c}(\sigma)\big)-1 \qquad (\text{indices mod } n), \]
up to the normalization $\sum_i d_i=0$, and $d_{i-n}=d_i+1$ is the quasi-periodicity of the runners. The relation $\sqsubseteq$ is containment of cores. Indeed, the criterion ``$\sum_{j\le i}\big(p_j(\mu)-p_j(\lambda)\big)\ge0$ for all $i$'' in the proof of \cite[Lemma~9.4]{LLMS10} is $F_\lambda\le F_\mu$. By \cite[Prop.~9.3]{LLMS10} it is the Bruhat order on the affine Grassmannian elements $f_\sigma$ whose window is the increasing list of $q_1(\sigma),\dots,q_n(\sigma)$. In this dictionary, Lemma~\ref{lem:beads}(ii) is the action of a reflection on the offset sequence \cite[(8.20)]{LLMS10}, Lemma~\ref{lem:cover-beads} is \cite[Lemma~9.4(1)]{LLMS10}, and Lemma~\ref{lem:ascent-step} is the lifting property of the Bruhat order \cite[Prop.~2.2.7]{BB05}. Lemma~\ref{lem:beads}(i) identifies the residue class with the cores whose sorted offsets $p+n\,d_{p+1}$ have consecutive gaps at most $n-1$, and Lemma~\ref{lem:lifting} describes the covers of the Bruhat order that stay inside this class (compare \cite[Lemma~9.4(2)]{LLMS10}, which describes all covers of cores, including those leaving the class). We nevertheless give direct proofs of these facts, since they are short.
\end{remark}

\begin{lemma}\label{lem:beads}
Let $\sigma\in\Sn$ and $q_p=q_p(\sigma)$.
\begin{enumerate}[label=\textup{(\roman*)}]
\item $Q(\sigma)$ lists the values of $\sigma$ in increasing order, that is, $\sigma(p)<\sigma(p')$ iff $q_p<q_{p'}$. If $\sigma(p')=\sigma(p)+1$ then $1\le q_{p'}-q_p\le n-1$. In particular, $i$ is a big ascent of $\sigma$ iff $q_i<q_{i+1}-1$, and $i$ is a small ascent iff $q_{i+1}=q_i+1$.
\item If $1\le i<j\le n$ and $\sigma\circ t_{ij}$ is obtained from $\sigma$ by adjacent swaps of entries differing by at least $2$, then $x(\sigma\circ t_{ij})$ is $x(\sigma)$ with the entries $i,j$ exchanged.
\item $Q(\sigma\circ\varrho)=Q(\sigma)-1$ up to adding a multiple of $n$ to all elements. Hence $F_{\sigma\circ\varrho}(j)=F_\sigma(j+1)+\mathrm{const}$ and $\sigma\mapsto\sigma\circ\varrho$ preserves $\sqsubseteq$.
\end{enumerate}
\end{lemma}
\begin{proof}
(i) If $\sigma(p')=\sigma(p)+1$ then $x_{p'}=x_p+[p'<p]$ by definition of cocharge, where $[p'<p]$ equals $1$ if $p'<p$ and $0$ otherwise, so $q_{p'}-q_p=p'-p+n[p'<p]\in[1,n-1]$. (ii) Each such swap leaves the $\epsilon_v$ of Lemma~\ref{lem:total_charge} unchanged, so the labels travel with the values (cf.\ the proof of Proposition~\ref{prop:charge-swap}). (iii) This is the formula for $\cochv(\sigma\circ\varrho)$ in the proof of Proposition~\ref{prop:cyclage}.
\end{proof}

\newcommand{\abacus}[1]{%
\begin{tikzpicture}[scale=0.62,every node/.style={font=\tiny}]
\foreach \p/\x in {#1}{
  \node at (\p,3) {\p};
  \foreach \l in {-1,0,1,2}{
    \pgfmathtruncatemacro\v{\p+4*\l}
    \ifnum\l>\x
      \node[circle,draw,inner sep=0pt,minimum size=11pt] at (\p,\l) {$\v$};
    \else
      \node[circle,draw,fill=black!75,text=white,inner sep=0pt,minimum size=11pt] at (\p,\l) {$\v$};
    \fi
    \ifnum\l=\x \draw (\p,\l) circle (9pt); \fi
  }
  \node at (\p,-1.75) {$\vdots$};
}
\end{tikzpicture}}

\begin{example}\label{ex:beads}
In $S_4$, the permutations $\sigma=1324$ and $\tau=3412$ lie in the class $S_4^{(0)}$, with $\ch(\sigma)=\ch(\tau)=4$ and
\[ \cochv(\sigma)=(0,1,0,1),\qquad \cochv(\tau)=(1,1,0,0), \]
which already have equal sums, so $x(\sigma)=\cochv(\sigma)$ and $x(\tau)=\cochv(\tau)$. Hence $q(\sigma)=(1,6,3,8)$ and $q(\tau)=(5,6,3,4)$. The abaci are drawn below. Runner $p$ is the $p$-th column, the integer $p+4\ell$ sits in row $\ell$, beads are filled, and the top bead of each runner is circled.
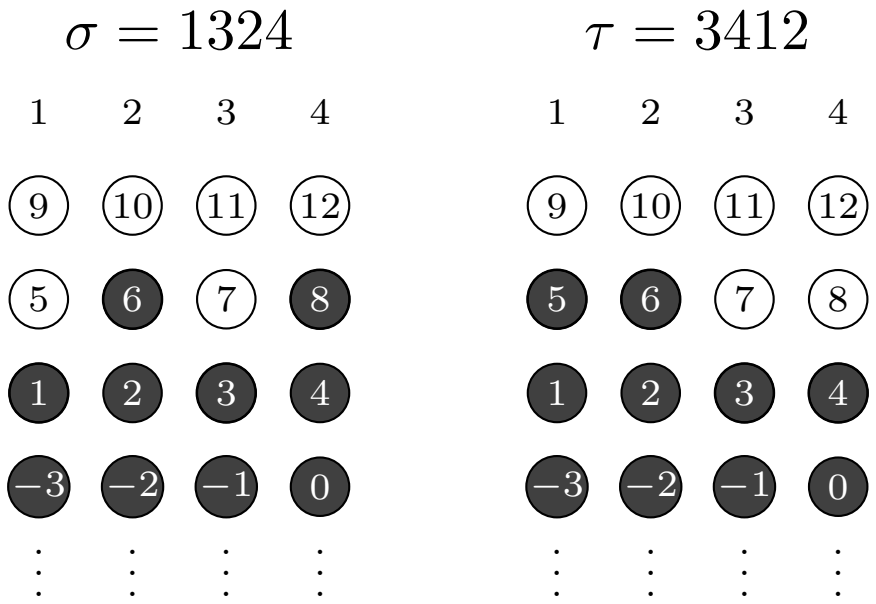
\begin{center}
\begin{tabular}{c@{\hspace{3em}}c}
$\sigma=1324$ & $\tau=3412$ \\[2pt]
\abacus{1/0,2/1,3/0,4/1} & \abacus{1/1,2/1,3/0,4/0}
\end{tabular}
\end{center}
Reading $Q(\sigma)=\{1,3,6,8\}$ in increasing order visits the positions $1,3,2,4$, which carry the values $1,2,3,4$ of $\sigma$, as in Lemma~\ref{lem:beads}(i). Moreover, the consecutive gaps $2,3,2$ are at most $n-1=3$. Position $1$ is a big ascent of $\sigma$ ($q_1=1<q_2-1=5$), while it is a small ascent of $\tau$ ($q_2=q_1+1=6$). Counting beads above $j$ gives
\[ \begin{array}{c|ccccccccc}
j & 0&1&2&3&4&5&6&7&8\\ \hline
F_\sigma(j) & 6&5&4&3&2&2&1&1&0\\
F_\tau(j) & 6&5&4&3&2&1&0&0&0
\end{array} \]
(for $j\le0$ both functions count the same beads), so $\sigma\sqsubseteq\tau$. To illustrate Lemma~\ref{lem:beads}(iii), note that $\sigma\circ\varrho=3241$ has $\cochv=(2,1,2,0)$ and $Q=\{9,6,11,4\}=\big(Q(\sigma)-1\big)+4$.
\end{example}

%%%%%%%%%%%%%%%%%%%%%%%%%%%%%%%%%%%%%%%%%%%%
\subsection{Arrows}
\label{subsec:arrows-beads}

\begin{theorem}\label{thm:arrow-beads}
If $\sigma\two\tau$, then $\sigma\sqsubseteq\tau$.
\end{theorem}
\begin{proof}
With $m$ as in Lemma~\ref{lem:shift-strong}, $\pi(p):=\cochv(\sigma)_p-m+\chv(\tau)_p+1$ defines a permutation $\pi$, while $\cochv(\tau)_p+\chv(\tau)_p+1=\tau(p)$ by Lemma~\ref{lem:sum-ch-coch}. Subtracting (the two cocharge vectors have equal sums after shifting by $m$),
\[ q_p(\sigma)=q_p(\tau)+n\big(\pi(p)-\tau(p)\big)\qquad(1\le p\le n). \]
In other words, runner $p$ of $\sigma$ is runner $p$ of $\tau$ with its top moved by $\pi(p)-\tau(p)$ beads. Fix $j$. Index runners by the values $v=\tau(p)$ and let $a_v=\lceil (q_p(\tau)-j)/n\rceil$, so that runner $p$ has $(a_v)_+$ beads above $j$ in $\tau$ and $(a_v+\pi_v-v)_+$ in $\sigma$, where $\pi_v=\pi(p)$. By Lemma~\ref{lem:beads}(i), $a_v$ is nondecreasing in $v$ with steps $0$ or $1$, so $b_v:=a_v-v$ is nonincreasing. We claim that
\[ \sum_v(b_v+\pi_v)_+\ \ge\ \sum_v(b_v+v)_+. \]
Indeed, suppose $u<v$ and $\pi_u>\pi_v$, so that $b_u\ge b_v$. The pairs $(b_u+\pi_u,\,b_v+\pi_v)$ and $(b_u+\pi_v,\,b_v+\pi_u)$ have the same sum, and the entries of the second pair lie between those of the first, since $b_v+\pi_v\le b_u+\pi_v\le b_u+\pi_u$ and $b_v+\pi_v\le b_v+\pi_u\le b_u+\pi_u$. By convexity of $t\mapsto t_+$, we get
\[ (b_u+\pi_u)_++(b_v+\pi_v)_+\ \ge\ (b_u+\pi_v)_++(b_v+\pi_u)_+, \]
so exchanging the values $\pi_u$ and $\pi_v$ does not increase the sum. Since $\pi$ can be sorted into the identity by finitely many such exchanges, the claim follows. Therefore,
\[ F_\sigma(j)=\sum_v(b_v+\pi_v)_+\ \ge\ \sum_v(b_v+v)_+=F_\tau(j). \qedhere \]
\end{proof}

\begin{example}\label{ex:arrow-beads}
Continuing Example~\ref{ex:beads}, $\cochv(\sigma)+\chv(\tau)=(0,1,0,1)+(1,2,0,1)=(1,3,0,2)$, so $\sigma\two\tau$ with $m=0$ and $\pi=(2,4,1,3)$. Then $\pi-\tau=(2,4,1,3)-(3,4,1,2)=(-1,0,0,1)$, and indeed
\[ q(\sigma)=(1,6,3,8)=(5,6,3,4)+4\,(-1,0,0,1)=q(\tau)+4(\pi-\tau). \]
Going from $\tau$ to $\sigma$, runner $1$ loses its top bead $5$ and runner $4$ gains the bead $8$. The bead $5$ effectively moves up to $8$, which is why $F_\sigma\ge F_\tau$, with strict inequality exactly for $5\le j\le7$ (see the table in Example~\ref{ex:beads}). For instance at $j=5$, indexing by the values $v=1,2,3,4$ of $\tau$ (in positions $3,4,1,2$), we get $a=(0,0,0,1)$, $b=a-(1,2,3,4)=(-1,-2,-3,-3)$, $(\pi_v)=(1,3,2,4)$, and
\[ F_\sigma(5)=0+1+0+1=2\ \ge\ F_\tau(5)=0+0+0+1=1. \]
\end{example}

%%%%%%%%%%%%%%%%%%%%%%%%%%%%%%%%%%%%%%%%%%%%
\subsection{Covers}
\label{subsec:covers-beads}

\begin{lemma}\label{lem:cover-beads}
If $\sigma\gtrdot_S\sigma\circ t_{ij}$, then $\sigma\circ t_{ij}\sqsubseteq\sigma$. Hence, for $\sigma,\tau$ in the same residue class, $\sigma\preceq_S\tau$ implies $\sigma\sqsubseteq\tau$.
\end{lemma}
\begin{proof}
By Lemma~\ref{lem:beads}(iii) we may assume $c=\sigma(i)>d=\sigma(j)$ with $i<j$. By the proof of Lemma~\ref{lem:bruhat-step} and Lemma~\ref{lem:beads}(ii), the tops $q_i>q_j$ become $q_j-\delta$ and $q_i+\delta$, with $\delta=j-i$. So runner $i$ loses the beads $l\equiv i$ with $q_j-\delta<l\le q_i$, and runner $j$ gains the beads $l+\delta$. Each lost bead $l$ increases $F(k)$ by one for $l\le k<l+\delta$ and changes nothing else.
\end{proof}

\begin{example}\label{ex:cover-beads}
In $S_4^{(0)}$ we have $3412\gtrdot_S 3142=3412\circ t_{23}$. Indeed, the values $(c,d)=(4,1)$ sit in the adjacent positions $2<3$, so no entry lies between them. Here $\delta=1$, and the tops $q_2=6$, $q_3=3$ of $3412$ become $q_3-\delta=2$ and $q_2+\delta=7$, so $Q(3142)=\{5,2,7,4\}$. Runner $2$ loses the bead $6$ and runner $3$ gains the bead $7$, so $F_{3142}=F_{3412}+\mathbf{1}_{\{6\}}$, that is, $F_{3142}(6)=1$, $F_{3412}(6)=0$, and the two functions agree elsewhere. Hence $3142\sqsubseteq3412$.
\end{example}

\begin{lemma}\label{lem:ascent-step}
Let $\sigma\sqsubseteq\tau$ and let $1\le i\le n-1$ be a big ascent of $\sigma$. If $i$ is a big ascent of $\tau$, then $\sigma\circ s_i\sqsubseteq\tau\circ s_i$. Otherwise, we have $\sigma\circ s_i\sqsubseteq\tau$.
\end{lemma}
\begin{proof}
Write $q_p=q_p(\sigma)$, $q'_p=q_p(\tau)$. By Lemma~\ref{lem:beads}(ii), passing from $\sigma$ to $\sigma\circ s_i$ moves each bead $k$ of runner $i+1$ with $k>q_i+1$ down to $k-1$. Hence $F_{\sigma\circ s_i}=F_\sigma-\mathbf{1}_J$ with $J=\{j\equiv i:\ q_i<j<q_{i+1}\}$, and likewise $F_{\tau\circ s_i}=F_\tau-\mathbf{1}_{J'}$, $J'=\{j\equiv i:\ q'_i<j<q'_{i+1}\}$, when $i$ is a big ascent of $\tau$. In both cases it suffices to show $F_\tau(j)<F_\sigma(j)$ for $j\in J\setminus J'$ (with $J'=\varnothing$ in the second case). Let $j\in J$. Then $j$ is not a bead of $\sigma$ and $j+1$ is.
\begin{itemize}
\item If $j\le q'_i$, then $j$ is a bead of $\tau$, so $F_\tau(j)=F_\tau(j-1)-1\le F_\sigma(j-1)-1=F_\sigma(j)-1$.
\item If $j>q'_i$ and $j\notin J'$, then $j+1>q'_{i+1}$ (when $i$ is not a big ascent of $\tau$, $q'_{i+1}\le q'_i+1\le j$ by Lemma~\ref{lem:beads}(i)), so $j+1$ is not a bead of $\tau$, and $F_\tau(j)=F_\tau(j+1)\le F_\sigma(j+1)=F_\sigma(j)-1$. \qedhere
\end{itemize}
\end{proof}

\begin{example}\label{ex:ascent-step}
Take $\sigma=1324\sqsubseteq\tau=3412$ as in Example~\ref{ex:beads}, and $i=1$, which is a big ascent of $\sigma$ but not of $\tau$. Here $q_1=1$ and $q_2=6$, so $J=\{5\}$. Passing to $\sigma\circ s_1=3124$, whose tops are $(5,2,3,8)$, the bead $6$ of runner $2$ is replaced by the bead $5$ of runner $1$, and $F_{3124}=F_{1324}-\mathbf{1}_{\{5\}}$. The lemma needs $F_\tau(5)<F_\sigma(5)$. Since $5\le q'_1=5$, we are in the first case. Thus $5$ is a bead of $\tau$, and $F_\tau(5)=F_\tau(4)-1=1<2=F_\sigma(5)$. So $3124\sqsubseteq3412$.
\end{example}

\begin{lemma}\label{lem:lifting}
Let $x\lessdot_S y$ and let $i$ be a big ascent of $x$ with $y\ne x\circ s_i$. Then $i$ is a big ascent of $y$ and $x\circ s_i\lessdot_S y\circ s_i$.
\end{lemma}
\begin{proof}
By rotation we may assume $1\le i\le n-1$. Write $x=y\circ t_{pq}$ with $(c,d)=(y(p),y(q))$ a big cyclic Bruhat descent of $y$, and $e=x(i)<f=x(i+1)$, $f\ge e+2$. Since $y\circ s_i$ and $x\circ s_i$ differ by exchanging the values $c,d$, it suffices to check that $i$ is a big ascent of $y$ and that $(c,d)$ is a big cyclic Bruhat descent of $y\circ s_i$. Recall that the latter means that every entry met strictly between $c$ and $d$, when $y\circ s_i$ is read cyclically to the right starting at $c$, is smaller than $d-1$ or larger than $c+1$. Below, we say that such an entry lies between $c$ and $d$, and similarly for $y$. If $\{i,i+1\}\cap\{p,q\}=\varnothing$ both are clear, and the case $\{i,i+1\}=\{p,q\}$ is excluded by $y\ne x\circ s_i$ and $e<f$. Otherwise, there are four cases. If $p=i$ ($e=d$), then $f$ lies between $c$ and $d$ in $y$, so $f\ge c+2$, and $f$ no longer lies between $c$ and $d$ in $y\circ s_i$. If $q=i$ ($e=c$), then $f\ge c+2$, and $f$ becomes an entry between $c$ and $d$ in $y\circ s_i$. If $p=i+1$ ($f=d$), then $e\le d-2$, and $e$ becomes an entry between $c$ and $d$ in $y\circ s_i$. Finally, if $q=i+1$ ($f=c$), then $e$ lies between $c$ and $d$ in $y$, so $e\le d-2$, and $e$ no longer lies between $c$ and $d$ in $y\circ s_i$. In each case, $i$ is a big ascent of $y$, and every entry between $c$ and $d$ in $y\circ s_i$ is smaller than $d-1$ or larger than $c+1$.
\end{proof}

\begin{example}\label{ex:lifting}
In $S_5$, let $y=23514$ and $x=21534=y\circ t_{24}$, a cover for the big cyclic Bruhat descent $(c,d)=(3,1)$ of $y$ (the only entry between them is $5\notin\{0,\dots,4\}$). Take $i=2$. Since $x(2)=1$ and $x(3)=5$, it is a big ascent of $x$, and we are in the case $p=i$, $e=d=1$, $f=5$. Then $f$ lies between $c$ and $d$ in $y$, and $f\ge c+2$. Moreover, in $y\circ s_2=25314$ the values $3,1$ become adjacent, so $f$ no longer lies between them, and indeed $x\circ s_2=25134=(y\circ s_2)\circ t_{34}$ is covered by $y\circ s_2$.
\end{example}

\begin{corollary}\label{cor:lifting}
If $i$ is a big ascent of both $\sigma$ and $\tau$ and $\sigma\circ s_i\preceq_S\tau\circ s_i$, then $\sigma\preceq_S\tau$.
\end{corollary}
\begin{proof}
Let $\phi(z)=z\circ s_i$ if $i$ is a big ascent of $z$, and $\phi(z)=z$ otherwise, so that $z\preceq\phi(z)$. Lemma~\ref{lem:lifting} shows that $x\lessdot_S y$ implies $\phi(x)\preceq_S\phi(y)$ (if $y=x\circ s_i$ then $\phi(x)=y\preceq_S\phi(y)$, and if $i$ is not a big ascent of $x$ then $\phi(x)=x\lessdot_S y\preceq_S\phi(y)$), so $\phi$ is order preserving. The same holds for $\psi(z)=z\circ s_i$ if $i$ is a big descent of $z$, $\psi(z)=z$ otherwise. Indeed, the complement $z\mapsto z^c$ maps residue classes to residue classes by \eqref{eq:complement}, exchanges big ascents and big descents, and maps big cyclic Bruhat descents $(c,d)$ to big cyclic Bruhat descents $(n+1-d,n+1-c)$ of $z^c\circ t_{ij}$ (the window $\{d-1,\dots,c+1\}$ is mapped onto $\{n-c,\dots,n+2-d\}$), so it is an anti-automorphism of $\preceq_S$, and $\psi=c\circ\phi\circ c$. Hence $\sigma=\psi(\sigma\circ s_i)\preceq_S\psi(\tau\circ s_i)=\tau$.
\end{proof}

%%%%%%%%%%%%%%%%%%%%%%%%%%%%%%%%%%%%%%%%%%%%
\subsection{Conclusion of the proof}
\label{subsec:conclusion}

\begin{theorem}\label{thm:bruhat-beads}
On each residue class $\Sn^{(\kappa)}$, the partial orders $\sqsubseteq$ and $\preceq_S$ coincide, that is, $\sigma\sqsubseteq\tau$ if and only if $\sigma\preceq_S\tau$. Consequently, if $\sigma\two\tau$, then $\sigma\preceq_S\tau$, and if moreover $\sigma\ne\tau$, then $\rk(\sigma)>\rk(\tau)$.
\end{theorem}
\begin{proof}
By Lemma~\ref{lem:cover-beads} it remains to show that $\sigma\sqsubseteq\tau$ implies $\sigma\preceq_S\tau$. We use induction on $\rk(\sigma)$. If $\sigma$ has no big cyclic ascent, it is the maximum of its class (Proposition~\ref{prop:max-min}). Then $\tau\preceq_S\sigma$, so $\tau\sqsubseteq\sigma$ by Lemma~\ref{lem:cover-beads}, and $\sigma=\tau$. Otherwise, after a rotation (which preserves $\sqsubseteq$, $\preceq_S$ and ranks), $\sigma$ has a big ascent $1\le i\le n-1$, and $\sigma\lessdot\sigma\circ s_i$ has smaller rank. If $i$ is not a big ascent of $\tau$, Lemma~\ref{lem:ascent-step} gives $\sigma\circ s_i\sqsubseteq\tau$, so $\sigma\lessdot\sigma\circ s_i\preceq_S\tau$ by induction. If $i$ is a big ascent of $\tau$, Lemma~\ref{lem:ascent-step} gives $\sigma\circ s_i\sqsubseteq\tau\circ s_i$, so $\sigma\circ s_i\preceq_S\tau\circ s_i$ by induction, and $\sigma\preceq_S\tau$ by Corollary~\ref{cor:lifting}. The last statements follow from Theorem~\ref{thm:arrow-beads} and Proposition~\ref{prop:bruhat}.
\end{proof}

Theorem~\ref{thm:bruhat-beads} contains Proposition~\ref{prop:strong-vs-bruhat}.

\begin{example}\label{ex:chain}
For the arrow $1324\two3412$ of Example~\ref{ex:arrow-beads}, the proof produces a chain as follows. Since $1$ is a big ascent of $1324$ but not of $3412$, we move to $3124\sqsubseteq3412$ (Example~\ref{ex:ascent-step}). Next, $3$ is a big ascent of $3124$ and a small ascent of $3412$, so we move to $3142\sqsubseteq3412$. Finally, $2$ is a big ascent of $3142$ and a descent of $3412$, and $3142\circ s_2=3412$. This gives
\[ 1324\ \lessdot\ 3124\ \lessdot\ 3142\ \lessdot\ 3412, \]
so $1324\preceq_S3412$ (here even $1324\preceq3412$) and $\rk(1324)-\rk(3412)=3$. The second case of the proof is needed, for instance, for $1324\sqsubseteq1342$ and $i=1$. In this case, both have a big ascent at $1$, and $1324\preceq_S1342$ is recovered from $3124\preceq_S3142$ by Corollary~\ref{cor:lifting}.
\end{example}

%%%%%%%%%%%%%%%%%%%%%%%%%%%%%%%%%%%%%%%%%%%%
\section*{Acknowledgment}

Gil is very grateful for the financial support and hospitality provided by the mathematics institute at the Universidad de Talca through their ``Programa de Estadías Cortas'' during the spring of 2025. He is also grateful for the support provided during a visit to the institute in June of 2026.

Lapointe is grateful for the financial support from Penn State Altoona during a short visit to Altoona in January of 2026.

%%%%%%%%%%%%%%%%%%%%%%%%%%%%%%%%%%%%%%%%%%%%
%%%%%%%%%%%%%%%%%%%%%%%%%%%%%%%%%%%%%%%%%%%%


\begin{thebibliography}{99}
\bibitem{ACR21} A.~Abram, N.~Chapelier-Laget, Ch.~Reutenauer, An order on circular permutations, \emph{Electron. J. Combin.} \textbf{28(3)} (2021), \#P3.31.
%
\bibitem{BMS02} H.~Barcelo, R.~Maule, and S.~Sundaram, On counting permutations by pairs of congruence classes of major index, \emph{Electron. J. Combin.} \textbf{9(1)} (2002), \#R21.
%
\bibitem{BB05} A.~Bj\"orner and F.~Brenti, \emph{Combinatorics of Coxeter groups}, Graduate Texts in Mathematics \textbf{231}, Springer, New York, 2005.
%
\bibitem{BKV18} J.-L.~Baril, S.~Kirgizov, and V.~Vajnovszki, Descent distribution on Catalan words avoiding a pattern of length at most three, \emph{Discrete Math.} \textbf{341} (2018), 2608--2615.
%
\bibitem{FLZ18} S.~Fu, Z.~Lin, and J.~Zeng, On two unimodal descent polynomials, \emph{Discrete Math.} \textbf{341} (2018), 2616--2626.
%
\bibitem{Gar80} A.~M.~Garsia, Combinatorial methods in the theory of Cohen--Macaulay rings, \emph{Adv. Math.} \textbf{38} (1980), 229--266.
%
\bibitem{GS84} A.~M.~Garsia and D.~Stanton, Group actions on Stanley--Reisner rings and invariants of permutation groups, \emph{Adv. Math.} \textbf{51} (1984), 107--201.
%
\bibitem{Han25} M.~Hanada, A charge monomial basis of the Garsia--Procesi ring, \emph{Algebr Comb.} \textbf{8} (2025), no.~6, 1617--1649.
%
\bibitem{Kitaev11} S.~Kitaev, \emph{Patterns in permutations and words}, Monographs in Theoretical Computer Science, an EATCS Series, Springer, Heidelberg, 2011.
% 
%\bibitem{LapM} L.~Lapointe, $m$-symmetric functions, non-symmetric Macdonald polynomials and positivity conjectures, \emph{Trans. Amer. Math. Soc.} \textbf{378} (2025), no.~12.
%
\bibitem{LLMS10} T.~Lam, L.~Lapointe, J.~Morse, and M.~Shimozono, Affine insertion and Pieri rules for the affine Grassmannian, \emph{Mem. Amer. Math. Soc.} \textbf{208} (2010), no.~977.
%
 \bibitem{LL26} L.~Lapointe, Orthogonal idempotents and non-symmetric Macdonald polynomials in the affine $0$-Hecke algebra, preprint, 2026.
%
\bibitem{LS78} A.~Lascoux and M.-P.~Sch\"utzenberger, Sur une conjecture de H.O. Foulkes, \emph{C.R. Acad. Sc. Paris} \textbf{286A} (1978), 323--324.
%
\bibitem{Mac95} I.G.~Macdonald, \emph{Symmetric Functions and Hall Polynomials}, 2nd ed., Oxford, 1995.
%
%\bibitem{Sloane} N. J. A.~Sloane, The On-Line Encyclopedia of Integer Sequences, \url{http://oeis.org}.
%

\end{thebibliography}
\end{document}